\pdfoutput=1
\documentclass[11pt]{amsart}

\usepackage[T1]{fontenc}
\usepackage[utf8]{inputenc}
\usepackage{amsmath,amssymb,amsthm,mathtools}
\usepackage{enumitem,microtype,xcolor}
\usepackage[plainpages=false,colorlinks=true,linkcolor=blue!55!black,citecolor=blue!55!black,urlcolor=blue!55!black]{hyperref}

\allowdisplaybreaks[3]
\numberwithin{equation}{section}

\makeatletter
\g@addto@macro\normalsize{%
  \abovedisplayskip=4.8pt plus 1.8pt minus 1.2pt
  \belowdisplayskip=4.8pt plus 1.8pt minus 1.2pt
  \abovedisplayshortskip=2.4pt plus 1.2pt minus 0.8pt
  \belowdisplayshortskip=2.8pt plus 1.2pt minus 0.8pt
}
\def\subsection{\@startsection{subsection}{2}%
  \z@{.72\linespacing\@plus.35\linespacing}{.28\linespacing}%
  {\normalfont\bfseries}}
\makeatother

\theoremstyle{plain}
\newtheorem{theorem}{Theorem}[section]
\newtheorem{lemma}{Lemma}[section]
\newtheorem{proposition}{Proposition}[section]

\theoremstyle{definition}
\newtheorem{definition}{Definition}[section]

\theoremstyle{remark}
\newtheorem{remark}{Remark}[section]
\newtheorem*{remark*}{Remark}

\newcommand{\R}{\mathbb{R}}
\newcommand{\Z}{\mathbb{Z}}
\newcommand{\sph}{\mathbb{S}}
\newcommand{\dd}{\,\mathrm{d}}
\newcommand{\supp}{\operatorname{supp}}
\newcommand{\dist}{\operatorname{dist}}
\newcommand{\essinf}{\operatorname*{ess\,inf}}
\newcommand{\Int}{\operatorname{int}}
\newcommand{\ip}[2]{\langle #1,#2\rangle}

\begin{document}

\title[Positive solutions without symmetry]{Infinitely many positive solutions of a nonlinear\\ Schr\"odinger equation without symmetry}

\author{Xinyue Zhang}
\address{Institute for Theoretical Sciences, Westlake University, Hangzhou 310030, China}
\email{zhangxinyue@westlake.edu.cn}


\begin{abstract}
We consider the nonlinear Schr\"odinger equation
\[
-\Delta u+V(x)u=u^{q-1},\qquad u>0\quad\text{in }\R^n,
\]
where $n\geq2$ and $2<q<2^*$.
Suppose that $V\in L^\infty(\R^n)$, $\essinf_{\R^n}V>0$, and
$V(x)=1+a|x|^{-\beta}+O(|x|^{-\beta-\theta})$ as $|x|\to\infty$,
with $a,\beta,\theta>0$.
We prove that if $\beta+\theta\geq1$, the equation has infinitely many solutions  
with pairwise distinct energies, without any symmetry assumption on $V$.
We use a topological intersection argument to bound the minimax levels from below. 
To overcome the loss of compactness, 
we distinguish these levels modulo the ground state energy of the limiting equation.
\end{abstract}

\maketitle

\baselineskip13.2pt
\parskip1.5pt

\section{Introduction}\label{sec:intro}

We consider the nonlinear Schr\"odinger equation
\begin{equation}\label{eq:problem}
-\Delta u+V(x)u=u^{q-1},\quad u>0\quad\text{in }\R^n,
\qquad u\in H^1(\R^n),
\end{equation}
where $n\geq 2$ and $2<q<2^*$, with $2^*=2n/(n-2)$ if
$n\geq 3$ and $2^*=\infty$ if $n=2$.
We assume that
\begin{enumerate}[label=\textup{(V)},leftmargin=2.8em]
\item\label{h:V}
$V\in L^\infty(\R^n)$, $\essinf_{\R^n}V>0$, and for some
$a,\beta,\theta>0$,
\begin{equation}\label{eq:power}
V(x)=1+\frac{a}{|x|^\beta}
       +O\left(\frac{1}{|x|^{\beta+\theta}}\right)
\qquad\text{as }|x|\to\infty.
\end{equation}
\end{enumerate}

For continuous radial potentials $V$, Wei and Yan~\cite{WY} 
proved the existence of infinitely many nonradial solutions of \eqref{eq:problem} for $\beta>1$. 
For each sufficiently large $k$, they constructed a solution with $k$ peaks
near $k$ equally spaced points on a circle.
Wang and Zhao~\cite{WZhao} subsequently extended this multiplicity result to all $\beta>0$.

Wei and Yan~\cite{WY} further conjectured that \eqref{eq:problem}
has infinitely many positive solutions for all $\beta,\theta>0$,
without any symmetry assumption on $V$.
The following theorem confirms their conjecture when
$\beta+\theta\geq 1$.

\begin{theorem}\label{th:main}
Assume \ref{h:V} with $\beta+\theta\geq 1$.
Then \eqref{eq:problem} has infinitely many solutions with pairwise distinct energies.
\end{theorem}

The energy functional associated with \eqref{eq:problem} is
\begin{equation}\label{eq:energy}
J(u)=\frac12\int_{\R^n}\bigl(|\nabla u|^2+V(x)u^2\bigr)\dd x
-\frac1q\int_{\R^n}u^q\dd x,
\qquad u\in H:=H^1(\R^n).
\end{equation}
As usual, we extend $s^q$, $s^{q-1}$ and $s^{q-2}$
by zero for $s\leq 0$. 
For $B\in L^\infty(\R^n)$, we denote by $J_B$ the functional
in \eqref{eq:energy} with $V$ replaced by $B$. 
Thus $J=J_V$.

The potential in Theorem~\ref{th:main} may be changed arbitrarily
on a bounded set, provided it remains bounded and uniformly positive.
For nonsymmetric potentials, Cerami, Passaseo and Solimini~\cite{CPS}
proved the existence of infinitely many positive solutions under
suitable decay assumptions when the potential is a small perturbation
of a positive constant. 
See also Ao and Wei~\cite{AW}.
In dimension two, Devillanova and Solimini~\cite{DS} removed the
smallness assumption under decay conditions which, 
for continuous potentials satisfying \ref{h:V}, 
cover the range $1\leq\beta<4$.

Using an intermediate Lyapunov--Schmidt reduction, 
del Pino, Wei and Yao~\cite{DPWY} constructed positive solutions of
arbitrarily large energy in the plane. 
They assumed that $V$ is locally H\"older continuous 
and satisfies \ref{h:V} with
\[
\beta\min\Big\{1,\frac{q-2}{2}\Big\}>2,
\qquad \theta>2.
\]
In higher dimensions they assumed an additional reflection symmetry. 
Under the same regularity and decay assumptions, 
He et al.~\cite{HLWW}
removed this symmetry assumption for $n\ge 3$.

Molle and Passaseo~\cite{MP15} announced a multiplicity
result covering all $\beta,\theta>0$ in \eqref{eq:power} and gave
a sketch of the proof.
In \cite{MP21} they proved the result under
additional assumptions, including exponential decay of the oscillation
of $V$ on spheres and convexity along rays of a weighted
average of $V$ outside a large ball.

To see how much angular variation is allowed in Theorem~\ref{th:main}, 
take $0<\beta<1$ and $\theta=1-\beta$.
The potential may then have the form
\[
V(x)=1+\frac{a}{|x|^\beta}+\frac{b(x)}{|x|}
\qquad\text{for all sufficiently large }|x|,
\]
where $b$ is an arbitrary bounded measurable function.
In particular, the angular oscillation of $V$ may be of order $|x|^{-1}$.

\smallskip
Our approach is motivated by a minimax principle that Wang and
the author~\cite{WZ} introduced to construct multipeak solutions
of a Neumann problem for the $p$-Laplacian. The author later
applied this principle to a $p$-Laplace equation in $\R^n$~\cite{Zhang}.
In both papers, one first minimizes the energy over a class of
peak functions with prescribed centers and coefficients and then
maximizes the resulting minimum over these parameters.

Without symmetry, the gradient flow need not preserve a circular
arrangement of the peaks. We therefore require the centers to lie
on a common circle only in the initial family. We then allow this
family to deform in the whole space $H$.

For a suitable sequence of integers $k\to\infty$, we construct
a family $f_k\colon \mathcal A_k\to H$ of trial functions with $k$ peaks
on a circle centered at the origin.
Both the amplitudes and the positions of the peaks along the
circle are allowed to vary, as are the radius of the circle
and the plane containing it.
We define the minimax level
\[
c_k=\inf_{h\in\mathcal D_k}\max_{x\in\mathcal A_k}J(h(x)),
\]
where $\mathcal D_k$ consists of all maps obtained from $f_k$
by continuous, energy-decreasing deformations in $H$ that
leave $f_k$ fixed on $\partial\mathcal A_k$.

The initial family provides an upper bound for $c_k$.
The main difficulty is to obtain a matching lower bound.
Following an idea of Karasev and Volovikov~\cite{KV},
we construct a second family of peak configurations by
successive splittings on the sphere $\sph^n$ along two
binary trees.
To these configurations we associate a family of constrained
functions which intersects the initial family transversely
at a single point.
We show that this intersection persists under admissible
deformations.
An energy estimate at the intersection then gives
\[
c_k>\max_{x\in\partial\mathcal A_k}J(f_k(x)).
\]
A standard gradient flow argument yields a Palais--Smale
sequence at level $c_k$.

We are thus left with the problem of loss of compactness.
Let $W$ be the unique positive radial solution in $H^1(\R^n)$ of
\begin{equation}\label{g1}
-\Delta W+W=W^{q-1} \qquad \text{in} \ \mathbb{R}^n, 
\end{equation}
see \cite{BerL,Frank,GNN,Kwong}, 
and let $m=J_1(W)$.
Since each peak escaping to infinity carries energy $m$,
we have
\[
c_k=J(u_k)+\ell_k m,
\]
where $u_k$ is a critical point of $J$, possibly zero,
and $\ell_k$ is a nonnegative integer.
Thus, following Devillanova and Solimini~\cite{DS},
it suffices to show that the minimax levels have infinitely
many distinct residues modulo $m$.

For $\beta\geq1$, this follows readily from the estimate
$ 0<c_k-km\rightarrow0$
as $k\to\infty$.
The case $0<\beta<1$ is considerably more delicate,
since $c_k-km$ tends to infinity.
To distinguish the minimax levels modulo $m$, we need
to determine their energies up to an error of $o(1)$.

The key observation is that the energy increments in both
families can be compared with the change in energy when
a peak is added at the end of a finite straight chain.
This leads to the asymptotic formula
\[
c_k=km+b(k)+o(1),
\]
where $b(k)$ is determined by the optimal spacing of the
peaks in the chain.

The advantage of using two binary trees is that we can
vary the number of leaves of the smaller tree while
keeping the larger one fixed.
As the trees grow, the differences between the corresponding
values of $b(k)$ can converge to arbitrarily small positive
limits.
It follows that the minimax levels have infinitely many
distinct residues modulo $m$, completing the proof of
Theorem~\ref{th:main}.

The paper is organized as follows.
In Section~\ref{sec:kkt}, we construct the auxiliary multipeak profiles and
establish the energy estimates. 
In Sections~\ref{sec:scale} and~\ref{sec:spherical-geometry},
we construct the two families of peak configurations and derive
the corresponding energy bounds. 
In Section~\ref{sec:intersection}, we complete the proof
of Theorem~\ref{th:main}.

\smallskip
\noindent\emph{Notation.}
Integrals without an indicated domain are taken over $\R^n$.
We write $\|\cdot\|_p$ for the norm in $L^p(\R^n)$ and equip
$H$ with its standard norm $\|u\|_H^2=\int(|\nabla u|^2+u^2)\dd x$.
We set $W_z(x)=W(x-z)$ and $\nu=(n-1)/2$. 
For positive $f$ and $g$, we write $f\asymp g$ if $cg\leq f\leq Cg$.

\section{Multipeak profiles and energy estimates}\label{sec:kkt}
In this section, we construct the projected multipeak profiles and establish the energy estimates
needed for the minimax argument.

From \cite{Frank, GNN, Kwong},
the ground state $W$ of \eqref{g1} is strictly decreasing in $r = |x|$ and vanishes at infinity,
and $W$ minimizes the Sobolev quotient and is nondegenerate up to translations:
\begin{equation}\label{eq:ground}
\frac{\|W\|_H^2}{\|W\|_q^2} = \inf_{v \in H \setminus \{0\}} \frac{\|v\|_H^2}{\|v\|_q^2},
\qquad
\ker J_1''(W) = \operatorname{span}\{\partial_1 W, \dots, \partial_n W\}.
\end{equation}
Moreover,
\begin{equation}\label{eq:tail}
W(r) \sim A_W r^{-\nu} e^{-r},
\qquad
\frac{W'(r)}{W(r)} \to -1,
\qquad
\frac{W''(r)}{W(r)} \to 1 \qquad \text{as } r \to \infty,
\end{equation}
where $A_W > 0$ is a constant.
Differentiating \eqref{g1}, we obtain $W'''(r)/W(r) \to -1$, and hence $|D^\alpha W| \le C W$ for $|\alpha| \le 3$.

For $\lambda \in [1, 2]$, the rescaled ground state $W^\lambda(x) = \lambda^{1/(q - 2)} W(\sqrt{\lambda}\,x)$ solves \eqref{eq:problem} with constant potential $\lambda$.
Set $M(\lambda) = J_\lambda(W^\lambda)$, so $M(1) = m$, and write $e_1 = (1, 0, \dots, 0)$.
Since $W^\lambda$ is a critical point of $J_\lambda$, its energy derivative and the pairwise interaction for $s > 0$ are
\[
M'(\lambda) = \frac{1}{2}\int (W^\lambda)^2\dd x,
\qquad
I_\lambda(s) = \int W^\lambda(x)^{q - 1} W^\lambda(x - s e_1)\dd x.
\]
By scaling and \eqref{eq:tail} \cite{BLi, WY}, uniformly in $\lambda \in [1, 2]$ as $s \to \infty$ and for $j = 1, 2$,
\begin{equation}\label{eq:I}
I_\lambda(s) \sim A(\lambda) s^{-\nu} e^{-\sqrt{\lambda}\,s},
\qquad
\frac{I_\lambda^{(j)}(s)}{I_\lambda(s)} = (-\sqrt{\lambda})^j + o(1),
\end{equation}
where
\[
A(\lambda) = \lambda^{q/(q - 2) - (n + \nu)/2} A_W \int W^{q - 1} e^{x_1}\dd x > 0.
\]

\subsection{The projected equation}\label{sec:proj}

Throughout, $c$ and $C$ denote positive constants that may vary from line to line and are independent of $k$ and the peak locations unless indicated otherwise; constants in this section may depend on $r_0$.
Fix $r_0 > 0$, to be chosen large in Sections~\ref{sec:scale} and~\ref{sec:intersection}.
Choose a radial cutoff $\chi \in C_c^\infty(\R^n)$ with $0 \le \chi \le 1$, $\chi = 1$ on $B_{r_0}(0)$, $\chi = 0$ outside $B_{2r_0}(0)$, and $|\nabla\chi| \le 2/r_0$, and set $Z_j = \chi\,\partial_j W$ for $1 \le j \le n$.

For a finite set $P = \{P_i\} \subset \R^n$, put $Z_{i,j} = Z_j(\cdot - P_i)$ and $W_P = \sum_{P_i \in P} W_{P_i}$.
Let $D(P)$ be the minimal distance between distinct points of $P$, with $D(P) = +\infty$ if $|P| \le 1$.
Assume $D(P) \ge D_0 > \max\{4r_0, 1\}$ and consider measurable potentials $B$ with $1 \le B \le 1 + \varepsilon_0$ for small $\varepsilon_0 \in (0, 1]$.
By volume comparison on unit annuli, we have
\begin{equation}\label{eq:packing}
|P \cap B_\rho(x)| \le C(1 + \rho)^n,
\qquad
\sum_{|P_i - x| \ge s} e^{-\sigma|x - P_i|} \le C e^{-\sigma' s}
\end{equation}
for all $x \in \R^n$, $\rho > 0$, $s \ge 0$, and $0 < \sigma' < \sigma$; in particular, $W_P$ is uniformly bounded in $L^\infty(\R^n)$.

Writing $\sum_{i, j}$ and $\max_{i, j}$ over $P_i \in P$ and $1 \le j \le n$, we seek $U = U_{B, P} \in H$ near $W_P$, with $U_{B, \varnothing} = 0$, and multipliers $(\lambda_{ij}) \in \R^{n|P|}$ solving
\begin{equation}\label{eq:kkt}
J_B'(U) = \sum_{i, j} \lambda_{ij} Z_{i,j},
\qquad
\int U Z_{i,j}\dd x = 0.
\end{equation}
Since $|P|$ will grow arbitrarily large while $\|W_P\|_H \asymp \sqrt{|P|}$, we work in weighted $L^\infty$ spaces.
Fix $\mu = 7/8$.
A positive function $\omega$ on $\R^n$ is \emph{admissible} if $\omega(x) \le e^{\mu|x - y|}\omega(y)$ for all $x, y \in \R^n$.
Let $X_\omega$ be the Banach space of continuous functions $u$ on $\R^n$ with finite norm $\|\omega u\|_\infty$.

Let $K = (-\Delta + 1)^{-1}$ be convolution with the Bessel kernel $G$ on $\R^n$.
Since $G$ and $\nabla G$ are integrable near $0$ and decay at infinity with rate $1 > \mu$, for any measurable $g$ with $\|\omega g\|_\infty < \infty$, the unique distributional solution $u \in X_\omega$ of $(-\Delta + 1)u = g$ is $u = K g \in C^1(\R^n)$, satisfying
\begin{equation}\label{eq:Kbound}
\|\omega K g\|_\infty + \|\omega \nabla K g\|_\infty \le C \|\omega g\|_\infty
\end{equation}
for a constant $C = C(n) > 0$.

For nonempty finite $P$, consider the linearized system $\mathcal L(v, \gamma) = (g, \zeta)$ given by
\begin{align*}
\bigl(-\Delta + B - (q - 1)W_P^{q - 2}\bigr)v - \sum_{i, j} \gamma_{ij} Z_{i,j} &= g, \\
\int v Z_{i,j}\dd x &= \zeta_{ij}.
\end{align*}

\begin{lemma}\label{lem:linear}
Suppose $D_0$ is large and $\varepsilon_0 \in (0, 1]$ is small, depending on $r_0$.
For any nonempty finite set $P \subset \R^n$ with $D(P) \ge D_0$, any admissible weight $\omega$, any measurable $g$ with $\|\omega g\|_\infty < \infty$, and any $\zeta \in \R^{n|P|}$, the system $\mathcal L(v, \gamma) = (g, \zeta)$ admits a unique solution $(v, \gamma) \in X_\omega \times \R^{n|P|}$.
Moreover, $v \in C^1(\R^n)$ and, uniformly in $|P|$, $P$, $B$, and $\omega$,
\begin{equation}\label{eq:weighted}
\|\omega v\|_\infty + \|\omega \nabla v\|_\infty + \max_{i, j} \omega(P_i)|\gamma_{ij}|
\le C\Bigl(\|\omega g\|_\infty + \max_{i, j} \omega(P_i)|\zeta_{ij}|\Bigr).
\end{equation}
\end{lemma}

\begin{proof}
The argument follows the standard weighted-$L^\infty$ blow-up method for multipeak problems \cite{CPY, DPWY, WY}; we sketch the proof to highlight uniformity in $|P|$, $B$, and $\omega$.
Rewrite the equation as $(-\Delta + 1)v = f$, where
\[
f = (1 - B)v + (q - 1)W_P^{q - 2}v + \sum_{i, j} \gamma_{ij} Z_{i,j} + g.
\]
Since the balls $B_{2r_0}(P_i) \supset \supp Z_{i,j}$ are disjoint and $\omega \le e^{2\mu r_0}\omega(P_i)$ on each ball, the system is equivalent to $v = K f$ with $\int v Z_{i,j}\dd x = \zeta_{ij}$.
In particular, $v \in C^1(\R^n)$, and by \eqref{eq:Kbound} we have $\|\omega\nabla v\|_\infty \le C\|\omega f\|_\infty$, so it suffices to estimate $v$ and $\gamma$.

\smallskip\noindent\emph{Step 1. A priori estimate.}
Suppose \eqref{eq:weighted} fails along a sequence with $D(P) \to \infty$ and $\|B - 1\|_\infty \to 0$, normalized so that
\[
\|\omega v\|_\infty + \max_{i, j} \omega(P_i)|\gamma_{ij}| = 1,
\qquad
\|\omega g\|_\infty + \max_{i, j} \omega(P_i)|\zeta_{ij}| \to 0.
\]
Choose $y_0 \in \R^n$ with $\omega(y_0)|v(y_0)| \ge 1/4$ if $\|\omega v\|_\infty \ge 1/2$, and otherwise choose a center $y_0 = P_i$ with $\max_j \omega(P_i)|\gamma_{ij}| \ge 1/2$.
Passing to a subsequence, we recenter at $y = y_0$ if $\dist(y_0, P) \to \infty$, or at a nearby peak $y = P_i$ with $|y_0 - P_i|$ bounded otherwise, and set
\[
\tilde v(x) = \omega(y)v(y + x)
\quad \text{and} \quad
\tilde f(x) = \omega(y)f(y + x).
\]
By admissibility, \eqref{eq:Kbound}, and the Arzel\`a--Ascoli theorem, $\tilde v$ subconverges locally uniformly to a limit $v_* \in C^1(\R^n)$ with $|v_*(x)| \le e^{\mu|x|}$.

If $\dist(y_0, P) \to \infty$, then $\tilde f \to 0$ almost everywhere by \eqref{eq:tail} and \eqref{eq:packing}; by dominated convergence in $\tilde v = K\tilde f$, we obtain $v_* = 0$, contradicting $|\tilde v(0)| \ge 1/4$.
Otherwise $y = P_i$, and along a subsequence $y_0 - P_i \to x_*$ and $(\omega(P_i)\gamma_{ij})_{j = 1}^n \to \gamma_* \in \R^n$ with $(v_*, \gamma_*) \ne (0, 0)$.
Passing to the limit, we have $\int v_* Z_j\dd x = 0$ and
\[
\bigl(-\Delta + 1 - (q - 1)W^{q - 2}\bigr)v_* = \sum_{j = 1}^n \gamma_{*,j} Z_j.
\]
Since $1 - (q - 1)W^{q - 2} \to 1 > \mu^2$ at infinity while $|v_*(x)| \le e^{\mu|x|}$, by standard comparison and elliptic estimates \cite{GT} we deduce that $v_*$ and $\nabla v_*$ decay exponentially, so $v_* \in H$.
Testing against $\partial_j W$, we get $\gamma_* = 0$, since
\[
\int Z_l\,\partial_j W\dd x = \delta_{lj}\int \chi|\partial_1 W|^2\dd x,
\]
with $\int \chi|\partial_1 W|^2\dd x > 0$.
Hence $v_* \in \ker J_1''(W)$, and from \eqref{eq:ground} and $\int v_* Z_j\dd x = 0$ we conclude that $v_* = 0$, a contradiction.

\smallskip\noindent\emph{Step 2. Existence.}
Since $W_P \to 0$ at infinity and $\|B - 1\|_\infty \le \varepsilon_0$ is small, the integral system on $X_\omega \times \R^{n|P|}$ is a compact perturbation of an invertible operator by \eqref{eq:Kbound} and the Arzel\`a--Ascoli theorem.
Existence and uniqueness follow from Step~1 and the Fredholm alternative.
\end{proof}

For nonempty finite $P \subset \R^n$, set $\omega_P(x) = \bigl(\sum_{P_i \in P} e^{-\mu|x - P_i|}\bigr)^{-1}$.
By \eqref{eq:packing}, $\omega_P$ is admissible with $c \le \omega_P$, $\omega_P(P_i) \le 1$, and $\omega_P^{-1} \in L^2(\R^n)$.

\begin{lemma}\label{lem:uniform}
There exists $\delta > 0$ small such that, for $D_0$ large and $\varepsilon_0 \in (0, 1]$ small depending on $r_0$, whenever $P \subset \R^n$ is nonempty and finite with $D(P) \ge D_0$ and $1 \le B \le 1 + \varepsilon_0$ is measurable, system \eqref{eq:kkt} admits a unique distributional solution $\bigl(U_{B, P}, (\lambda_{ij})\bigr)$ satisfying
\[
U_{B, P} - W_P \in X_{\omega_P}
\quad \text{and} \quad
\|\omega_P(U_{B, P} - W_P)\|_\infty + \max_{i, j} |\lambda_{ij}| \le \delta.
\]
Moreover, $U_{B, P} \in H \cap C^1(\R^n)$ is relabeling-invariant and equivariant under isometries preserving $B$, and, uniformly in $|P|$, $P$, and $B$,
\begin{equation}\label{eq:unif}
\|\omega_P(U_{B, P} - W_P)\|_\infty + \|\omega_P \nabla(U_{B, P} - W_P)\|_\infty + \max_{i, j} |\lambda_{ij}|
\le C\Bigl(\|\omega_P(B - 1)W_P\|_\infty + e^{-c D(P)}\Bigr).
\end{equation}
Finally, for fixed $l = |P| \ge 1$, the map $(P, B) \mapsto \bigl(U_{B, P}, (\lambda_{ij})\bigr)$ extends locally near any $(P^0, B^0)$ to a $C^1$ map from $(\R^n)^l \times L^\infty(\R^n)$ into $X_{\omega_{P^0}} \times \R^{nl}$ and $H \times \R^{nl}$, still solving \eqref{eq:kkt} in integral form.
\end{lemma}

\begin{proof}
The construction is a standard Lyapunov--Schmidt reduction in $X_{\omega_P}$ \cite{AM, CPY, WY}.

\smallskip\noindent\emph{Step 1. Existence, estimate, and symmetry.}
Write $U = W_P + v$, $\gamma = (\lambda_{ij})$, and $\zeta_0 = \bigl(-\int W_P Z_{i,j}\dd x\bigr)$.
With the nonlinear remainder
\[
\mathcal N(v) = W_P^{q - 1} + (q - 1)W_P^{q - 2}v - (W_P + v)^{q - 1},
\]
we rewrite \eqref{eq:kkt} as $\mathcal L(v, \gamma) = \bigl(-J_B'(W_P) - \mathcal N(v),\, \zeta_0\bigr)$.
At any $x \in \R^n$, for a nearest center $P_{i_0} \in P$ we have $|x - P_i| \ge D(P)/2$ for all $i \ne i_0$, and by \eqref{eq:tail} we get
\[
\biggl|\sum_{P_i \in P} W_{P_i}(x)^{q - 1} - W_P(x)^{q - 1}\biggr|
\le C \sum_{i \ne i_0} W_{P_i}(x)
\le C e^{-c D(P)} \omega_P(x)^{-1}.
\]
Adding $(B - 1)W_P$ and using the parity of $Z_j$ with \eqref{eq:tail} and \eqref{eq:packing}, we obtain
\[
\|\omega_P J_B'(W_P)\|_\infty
\le \|\omega_P(B - 1)W_P\|_\infty + C e^{-c D(P)},
\qquad
\max_{i, j} |\zeta_{0, ij}| \le C e^{-c D(P)}.
\]

Since $X_{\omega_P} \hookrightarrow L^\infty(\R^n)$ and $s \mapsto s^{q - 2}$ is uniformly continuous on bounded sets, we have
\[
\|\omega_P(\mathcal N(v_1) - \mathcal N(v_2))\|_\infty \le \eta(\delta)\|\omega_P(v_1 - v_2)\|_\infty
\]
whenever $\|\omega_P v_1\|_\infty, \|\omega_P v_2\|_\infty \le \delta$, where $\eta(\delta) \to 0$ as $\delta \downarrow 0$.
By Lemma~\ref{lem:linear}, for small $\delta, \varepsilon_0$ and large $D_0$, the associated fixed-point map is a contraction on the closed $\delta$-ball of $X_{\omega_P} \times \R^{n|P|}$.
By the Banach fixed point theorem, we obtain existence, uniqueness, and \eqref{eq:unif}; since $\omega_P^{-1} \in L^2(\R^n)$, we also have $U_{B, P} \in H \cap C^1(\R^n)$.
Relabeling invariance and isometry equivariance follow from uniqueness once the right-hand side of \eqref{eq:unif} is small relative to $\delta$.

\smallskip\noindent\emph{Step 2. Local $C^1$ dependence.}
Fix $l \ge 1$, $(P^0, B^0)$, and $\bar\omega = \omega_{P^0}$.
With $U = W_P + v$, the integral form $\mathcal F(v, \gamma; P, B) = 0$ of \eqref{eq:kkt} is locally $C^1$ on $X_{\bar\omega} \times \R^{nl}$ by \eqref{eq:tail} and \eqref{eq:Kbound}.
At $(v^0, \gamma^0; P^0, B^0)$, $D_{(v, \gamma)}\mathcal F$ replaces $W_{P^0}^{q - 2}$ by $U_{B^0, P^0}^{q - 2}$ inside $K$, so it is invertible by Lemma~\ref{lem:linear} and \eqref{eq:unif} for $D_0$ large and $\varepsilon_0$ small, independently of $l$, $P^0$, and $B^0$.
Since $\bar\omega^{-1} \in L^2(\R^n)$, by the implicit function theorem we obtain a local $C^1$ branch in $X_{\bar\omega} \times \R^{nl}$ and $H \times \R^{nl}$, matching $\bigl(U_{B, P} - W_P, (\lambda_{ij})\bigr)$ by uniqueness.
\end{proof}

Next, we show that adding a peak at $z$ alters the profile with exponential decay away from $z$.

\begin{lemma}\label{lem:single}
After enlarging $D_0$ and reducing $\varepsilon_0$ if necessary depending on $r_0$, for any finite set $P \subset \R^n$ and $z \in \R^n$ with $D(P \cup \{z\}) \ge D_0$, we have
\begin{equation}\label{eq:single}
\bigl|U_{B, P \cup \{z\}}(x) - U_{B, P}(x)\bigr| + \bigl|\nabla\bigl(U_{B, P \cup \{z\}} - U_{B, P}\bigr)(x)\bigr|
\le C e^{-\mu|x - z|}
\qquad \text{for all } x \in \R^n,
\end{equation}
uniformly in $|P|$, $P$, $z$, and $B$.
\end{lemma}

\begin{proof}
The bound is trivial if $z \in P$ and follows from \eqref{eq:tail} and \eqref{eq:unif} if $P = \varnothing$.
Assume $P \ne \varnothing$ and $z \notin P$.
Put $v = U_{B, P \cup \{z\}} - U_{B, P}$, let $\gamma$ denote the multiplier differences on $P$, and let $\lambda_{zj}$ be the multipliers at $z$.
For $\omega(x) = e^{\mu|x - z|}$, since $P$ is finite, we have $\omega \le C_{P, z}\omega_P$, and hence $v \in X_\omega$.
Subtracting \eqref{eq:kkt} for $P \cup \{z\}$ and $P$, we obtain $\mathcal L(v, \gamma) = (g, 0)$, where
\begin{align*}
g &= \bigl(g_* - (q - 1)W_P^{q - 2}\bigr)v + \sum_{j = 1}^n \lambda_{zj} Z_j(\cdot - z), \\
g_* &= (q - 1)\int_0^1 (U_{B, P} + t v)^{q - 2}\dd t.
\end{align*}
By Lemma~\ref{lem:uniform}, $g$ is bounded with $\|\omega g\|_\infty < \infty$.
By \eqref{eq:tail} and \eqref{eq:unif}, we have $\|U_{B, P} + t v - W_P\|_{L^\infty(\R^n \setminus B_R(z))} \to 0$ uniformly in $t \in [0, 1]$ as $R, D_0 \to \infty$ and $\varepsilon_0 \to 0$.
Let $C_1$ denote the constant in \eqref{eq:weighted}.
By uniform continuity of $s \mapsto s^{q - 2}$, we take $R, D_0$ large and $\varepsilon_0$ small so that
\[
C_1\bigl\|g_* - (q - 1)W_P^{q - 2}\bigr\|_{L^\infty(\R^n \setminus B_R(z))} \le \frac{1}{2}.
\]
Since $\supp Z_j(\cdot - z) \subset B_{2r_0}(z) \subset B_R(z)$, by Lemma~\ref{lem:linear} we have
\[
\|\omega v\|_\infty + \|\omega \nabla v\|_\infty
\le C_1\|\omega g\|_\infty
\le \frac{1}{2}\|\omega v\|_\infty + C_1 e^{\mu R}\|g\|_\infty.
\]
Absorbing $\|\omega v\|_\infty/2$ into the left-hand side, we deduce \eqref{eq:single}.
\end{proof}

\subsection{Energy estimates}\label{sec:est}

We denote the reduced energy by $F_B(P) = J_B(U_{B, P})$, with $F_B(\varnothing) = 0$.
For a finite set $S \subset \R^n$ and distinct points $P_i, P_j \notin S$, define
\[
\Delta_i F_B(S) = F_B(S \cup \{P_i\}) - F_B(S),
\qquad
\Delta_i \Delta_j F_B(S) = \Delta_i F_B(S \cup \{P_j\}) - \Delta_i F_B(S).
\]
For a constant potential $B \equiv \lambda \in [1, 1 + \varepsilon_0]$, we write $U_{\lambda, P}$ and $F_\lambda(P)$.
For small $\varepsilon_0$, by radial symmetry and the uniqueness in Lemma~\ref{lem:uniform}, we have $U_{\lambda, \{z\}} = W^\lambda(\cdot - z)$ and $F_\lambda(\{z\}) = M(\lambda)$.
Below, all center sets have minimal separation at least $D_0$, and all constants are uniform in $1 \le B \le 1 + \varepsilon_0$.

We first show that distant peaks have only an exponentially small effect on $\Delta_i F_B(S)$.

\begin{lemma}\label{lem:mix}
For any finite set $S \subset \R^n$ and distinct $P_i, P_j \notin S$ with $D(S \cup \{P_i, P_j\}) \ge D_0$,
\begin{equation}\label{eq:mix}
|\Delta_i \Delta_j F_B(S)| \le C e^{-3|P_i - P_j|/4}.
\end{equation}
Moreover, removing any subset of $S$ at distance at least $s \ge 0$ from $P_i \notin S$ changes $\Delta_i F_B(S)$ by at most $C e^{-3s/4}$.
\end{lemma}

\begin{proof}
Write $u$, $u_i$, $u_j$, and $u_{ij}$ for the profiles on $S$, $S \cup \{P_i\}$, $S \cup \{P_j\}$, and $S \cup \{P_i, P_j\}$, and set $v_i = u_i - u$, $v_j = u_j - u$, and $w = u_i + u_j - u$.
Since $|x - P_i| + |x - P_j| \ge |P_i - P_j|$ and $13/16 < \mu = 7/8$, by the fundamental theorem of calculus, Lemma~\ref{lem:uniform}, and \eqref{eq:single}, we obtain
\[
\bigl|J_B(w) - J_B(u_i) - J_B(u_j) + J_B(u)\bigr|
= \biggl|\int_0^1 \!\int_0^1 J_B''(u + t_1 v_i + t_2 v_j)[v_i, v_j]\dd t_1 \dd t_2\biggr|
\le C e^{-13|P_i - P_j|/16}.
\]
Since $w - u_{ij} = (u_i - u_{ij}) + (u_j - u) = (u_j - u_{ij}) + (u_i - u)$, from \eqref{eq:single} we have
\[
|w - u_{ij}| + |\nabla(w - u_{ij})|
\le C\min\bigl\{e^{-\mu|x - P_i|},\, e^{-\mu|x - P_j|}\bigr\},
\qquad
\|w - u_{ij}\|_H^2 \le C e^{-13|P_i - P_j|/16}.
\]
Denote the multipliers of $u_{ij}$ at $P_i$ and $P_j$ by $\lambda_{il}$ and $\lambda_{jl}$.
Expanding $J_B(w)$ around $u_{ij}$ and using \eqref{eq:kkt} to cancel all pairings with $Z_{p, l}$ for $P_p \in S$, we get
\begin{align*}
J_B(w) - J_B(u_{ij})
&= \sum_{l = 1}^n \biggl(\lambda_{il}\int (u_j - u) Z_{i, l}\dd x + \lambda_{jl}\int (u_i - u) Z_{j, l}\dd x\biggr) + O(\|w - u_{ij}\|_H^2) \\
&= O\bigl(e^{-13|P_i - P_j|/16}\bigr),
\end{align*}
by \eqref{eq:single} and the uniform boundedness of the multipliers.
Combining the above estimates, we obtain
\[
|\Delta_i \Delta_j F_B(S)| \le C e^{-13|P_i - P_j|/16},
\]
which proves \eqref{eq:mix}.
Removing the distant points of $S$ one by one and summing via \eqref{eq:packing}, we deduce the second claim since $3/4 < 13/16$.
\end{proof}

When $0 < \beta < 1$ and $a > 0$, fix a smooth radial potential $B_*$ with $1 \le B_* \le 1 + \varepsilon_0$ such that $B_*(x) = 1 + a|x|^{-\beta}$ outside a large ball.
Since $B_*$ varies slowly near infinity, we may freeze it at $B_*(P_i)$ when computing $\Delta_i F_{B_*}(S)$.

\begin{lemma}\label{lem:freeze}
Suppose $0 < \beta < 1$ and $a > 0$.
Let $S \subset \R^n$ be finite and let $P_i \notin S$ satisfy $D(S \cup \{P_i\}) \ge D_0$ and $|P_i| \ge r$ for large $r$.
With $\lambda_i = B_*(P_i)$, we have, uniformly in $|S|$, $S$, and $P_i$,
\begin{equation}\label{eq:freeze}
\Delta_i F_{B_*}(S) = \Delta_i F_{\lambda_i}(S) + O(r^{-1 - \beta}).
\end{equation}
\end{lemma}

\begin{proof}
For $t \in [0, 1]$, set $B_t = \lambda_i + t(B_* - \lambda_i)$.
By Lemma~\ref{lem:uniform}, we may differentiate the orthogonality conditions in \eqref{eq:kkt} to get $J_{B_t}'(U_{B_t, S})[\partial_t U_{B_t, S}] = 0$, and hence
\[
\frac{\dd}{\dd t} F_{B_t}(S) = \frac{1}{2}\int (B_* - \lambda_i) U_{B_t, S}^2\dd x.
\]
The same identity holds for $S = \varnothing$ and $S \cup \{P_i\}$.
Subtracting and integrating over $t \in [0, 1]$, we obtain
\[
\Delta_i F_{B_*}(S) - \Delta_i F_{\lambda_i}(S)
= \frac{1}{2}\int_0^1 \!\int (B_* - \lambda_i)\bigl(U_{B_t, S \cup \{P_i\}}^2 - U_{B_t, S}^2\bigr)\dd x\dd t.
\]

By Lemma~\ref{lem:uniform} and \eqref{eq:single}, we have $\bigl|U_{B_t, S \cup \{P_i\}}^2 - U_{B_t, S}^2\bigr| \le C e^{-\mu|x - P_i|}$.
Take $r$ large enough that $B_*(x) = 1 + a|x|^{-\beta}$ on $\{|x| \ge r/2\}$.
Then $|B_*(x) - \lambda_i| \le C r^{-1 - \beta}|x - P_i|$ on $B_{r/2}(P_i)$, while $|B_* - \lambda_i| \le \varepsilon_0$ everywhere.
Splitting the integral over $B_{r/2}(P_i)$ and its complement, we deduce \eqref{eq:freeze}:
\begin{align*}
\bigl|\Delta_i F_{B_*}(S) - \Delta_i F_{\lambda_i}(S)\bigr|
&\le C r^{-1 - \beta}\int_{B_{r/2}(P_i)} |x - P_i| e^{-\mu|x - P_i|}\dd x \\
&\quad + C \int_{\R^n \setminus B_{r/2}(P_i)} e^{-\mu|x - P_i|}\dd x
\le C r^{-1 - \beta}. \qedhere
\end{align*}
\end{proof}

Next, we compare $J$ with $J_B$.
Put $Y = \chi W$ and $Y_i = Y(\cdot - P_i)$.
For $V \in L^\infty(\R^n)$ and $|b_i| \le 1$, set $f = U_{B, P} + \sum_{P_i \in P} b_i Y_i$, and let $\tau_r = \|V - B\|_{L^\infty(|x| \ge r/2)}$ for $r \ge 1$.

\begin{lemma}\label{lem:compare}
Suppose $r \ge 1$, $|P| \le k$, $D(P) \ge D_0$, and $|P_i| \ge r$ for all $P_i \in P$.
Then, with $c, C > 0$ depending on $\|V\|_\infty$ but independent of $k$, $r$, $P$, $B$, and $b$,
\begin{equation}\label{eq:physraw}
|J(f) - J_B(f)| \le C k \tau_r + C e^{-c r},
\qquad
\|J'(f) - J_B'(f)\|_{H^*} \le C \sqrt{k}\,\tau_r + C e^{-c r}.
\end{equation}
If $V$ satisfies \ref{h:V} with $0<\beta<1$ and $\beta+\theta\ge1$, $B=B_*$, and $r\asymp k\log k$, then uniformly in $P$ and $b$ as $k\to\infty$,
\begin{equation}\label{eq:physical}
|J(f) - J_{B_*}(f)| + \|J'(f) - J_{B_*}'(f)\|_{H^*} = o(1).
\end{equation}
\end{lemma}

\begin{proof}
Assume $P \ne \varnothing$.
By \eqref{eq:tail}, \eqref{eq:packing}, and \eqref{eq:unif}, $|f(x)| \le C\sum_{P_i \in P} e^{-\mu|x - P_i|}$ is uniformly bounded on $\R^n$ and at most $C e^{-3r/8}$ on $B_{r/2}(0)$ since $\mu = 7/8 > 3/4$.
Hence
\[
\|f\|_2^2 \le C k,
\qquad
\int_{B_{r/2}(0)} f^2\dd x \le C e^{-r/2}.
\]
Splitting the two relations
\[
J(f) - J_B(f) = \frac{1}{2}\int (V - B)f^2\dd x,
\qquad
\|J'(f) - J_B'(f)\|_{H^*} \le \|(V - B)f\|_2
\]
over $B_{r/2}(0)$ and $\{|x| \ge r/2\}$, we obtain \eqref{eq:physraw}.
For $B = B_*$, by \eqref{eq:power} we have $\tau_r = O(r^{-\beta - \theta})$; since $\beta + \theta \ge 1$ and $r \asymp k\log k$, we get $k\tau_r = O(k/r) = o(1)$, which proves \eqref{eq:physical}.
\end{proof}

\subsection{Energy expansion for finitely many peaks}\label{sec:exp}

\begin{lemma}\label{lem:finite}
There exists $\eta_0 \in (0, 1)$ depending only on $q$ such that, for $D_0$ large, $\varepsilon_0 > 0$ small, and any integer $N \ge 1$, whenever $1 \le |P| = l \le N$, $D(P) \ge D_0$, and $1 \le \lambda \le 1 + \varepsilon_0$, the map $P \mapsto F_\lambda(P)$ is $C^2$ on ordered configurations $P \in (\R^n)^l$ and satisfies
\begin{equation}\label{eq:finite}
\begin{gathered}
F_\lambda(P) = l M(\lambda) - \sum_{1 \le i < j \le l} I_\lambda(|P_i - P_j|) + R_\lambda(P), \\
\sum_{|\alpha| \le 2} |D_P^\alpha R_\lambda(P)| \le C_N e^{-(1 + \eta_0)D(P)},
\end{gathered}
\end{equation}
for a constant $C_N > 0$ depending on $N$ and $r_0$.
Moreover, for fixed $P$, $\lambda \mapsto F_\lambda(P)$ is $C^2$ on $[1, 1 + \varepsilon_0]$ with $|\partial_\lambda^2 F_\lambda(P)| \le C_N$, and $\partial_\lambda F_\lambda(P) \to l M'(\lambda)$ as $D(P) \to \infty$, uniformly in $\lambda$.
\end{lemma}

\begin{proof}
When $l = 1$, both claims follow from $F_\lambda(\{z\}) = M(\lambda) = \lambda^{q/(q - 2) - n/2} m$.
Assume $l \ge 2$, and let $\partial, \partial'$ denote arbitrary first-order partial derivatives in the coordinates of $P \in (\R^n)^l$.

\smallskip\noindent\emph{Step 1. Approximate energy and residual.}
Write $W_i^\lambda = W^\lambda(\cdot - P_i)$, $U_0 = \sum_{i = 1}^l W_i^\lambda$, and $D = D(P)$.
Since $q - 2$ may lie below $\mu$ when $2 < q < 3$, set $\mu_0 = \min\{1/2, (q - 2)/2\} \in (0, \mu)$ and choose $\tau, \eta_0$ depending only on $q$ with
\[
\frac{1}{2} < \tau < \min\Bigl\{1,\, \frac{q - 1 - \mu_0}{2}\Bigr\},
\qquad
0 < \eta_0 < \min\Bigl\{2\tau - 1,\, 1,\, \frac{q}{2} - 1\Bigr\}.
\]
The admissible weight $\omega_0(x) = \bigl(\sum_{i = 1}^l e^{-\mu_0|x - P_i|}\bigr)^{-1}$ satisfies $c \le \omega_0$, $\omega_0(P_i) \le 1$, and $\|\omega_0^{-1}\|_2 \le C_N$.

Set $g_0 = J_\lambda'(U_0) = \sum_{i = 1}^l (W_i^\lambda)^{q - 1} - U_0^{q - 1}$.
Working on the region where $W_1^\lambda$ is largest, as in the standard multipeak expansion \cite{AM, BLi, CPY, WY}, we use \eqref{eq:tail} to obtain
\[
\|\omega_0 g_0\|_\infty + \|\omega_0 \partial g_0\|_\infty + \|\omega_0 \partial'\partial g_0\|_\infty
\le C_N e^{-\tau D},
\]
and the same $O_N(e^{-\tau D})$ bound in $L^2(\R^n)$ and $H^*$.
By the same computation, since $\min\{2, q/2\} > 1 + \eta_0$, the approximate energy $J_\lambda(U_0)$ is $C^2$ in $P$ and satisfies \eqref{eq:finite}; see \cite{BLi, CPY, WY}.

\smallskip\noindent\emph{Step 2. Projection remainder and first derivative.}
Write $U = U_{\lambda, P} = U_0 + w$, define $\mathcal B : \R^{nl} \to H^*$ by $\mathcal B\gamma = \sum_{i, j} \gamma_{ij} Z_{i,j}$ with adjoint $(\mathcal B^* v)_{ij} = \int v Z_{i,j}\dd x$, and equip $\R^{nl}$ with the Euclidean norm.
Then $J_\lambda'(U_0 + w) = \mathcal B\gamma$, and $\zeta = \mathcal B^* w = -\mathcal B^* U_0$ satisfies, by parity and \eqref{eq:tail},
\[
|\zeta| + |\partial\zeta| + |\partial'\partial\zeta| \le C_N e^{-\tau D}.
\]
Since $U_0$ and $U$ are uniformly close to $W_P$ in $L^\infty(\R^n)$ for small $\varepsilon_0$ and large $D_0$, replacing $W_P^{q - 2}$ in $\mathcal L$ by $U^{q - 2}$ or $m_w = \int_0^1 (U_0 + t w)^{q - 2}\dd t$ is a small perturbation in $X_{\omega_0}$.
Enlarging $D_0$ and reducing $\varepsilon_0$ once, independently of $N$, we absorb this perturbation into Lemma~\ref{lem:linear} at $\omega = \omega_0$.
Hence any weak solution $(v, \tilde\gamma) \in X_{\omega_0} \times \R^{nl}$ of $J_\lambda''(U)v - \mathcal B\tilde\gamma = g$, or with $m_w$ in place of $U^{q - 2}$, and $\mathcal B^* v = \tilde\zeta$, with $\|\omega_0 g\|_\infty < \infty$, satisfies
\begin{equation}\label{eq:linU}
\|\omega_0 v\|_\infty + \|\omega_0\nabla v\|_\infty + \max_{i, j}|\tilde\gamma_{ij}|
\le C\Bigl(\|\omega_0 g\|_\infty + \max_{i, j}|\tilde\zeta_{ij}|\Bigr).
\end{equation}
Since $(-\Delta + \lambda - (q - 1)m_w)w - \mathcal B\gamma = -g_0$, we apply \eqref{eq:linU} to $(w, \gamma)$ and obtain
\[
\|\omega_0 w\|_\infty + \|w\|_H + |\gamma| \le C_N e^{-\tau D}.
\]

Near any base configuration $P^0$, by Lemma~\ref{lem:uniform}, $(w, \gamma)$ is locally $C^1$ into $X_{\omega_{P^0}} \times \R^{nl}$ and $H \times \R^{nl}$, so $\partial w \in X_{\omega_0} \cap H$ because $\mu_0 < \mu$.
Differentiating the system for $(w, \gamma)$, we get
\begin{align*}
J_\lambda''(U)\partial w - \mathcal B(\partial\gamma)
&= -\partial g_0 + (q - 1)(U^{q - 2} - U_0^{q - 2})\partial U_0 + (\partial\mathcal B)\gamma, \\
\mathcal B^*(\partial w) &= \partial\zeta - (\partial\mathcal B^*)w.
\end{align*}
Comparing $|w|$ with $U_0/2$, we have $|(U^{q - 2} - U_0^{q - 2})\partial U_0| \le C_N|w|$, and by \eqref{eq:linU} we obtain
\[
\|\partial w\|_H + |\partial\gamma| \le C_N e^{-\tau D}.
\]

\smallskip\noindent\emph{Step 3. Second derivatives of the energy remainder.}
Set $E_w = J_\lambda(U_0 + w) - J_\lambda(U_0)$, so $|E_w| \le C_N e^{-2\tau D}$, and define
\[
\mathcal N = J_\lambda'(U_0 + w) - g_0 - J_\lambda''(U_0)w = U_0^{q - 1} + (q - 1)U_0^{q - 2}w - (U_0 + w)^{q - 1}.
\]
To avoid differentiating $w$ twice when $2 < q < 3$, we use the system for $(w, \gamma)$ and the symmetry of $J_\lambda''(U_0)$ to rewrite $\partial E_w$ as
\begin{align*}
\partial E_w
&= \ip{J_\lambda'(U_0 + w)}{\partial U_0 + \partial w} - \ip{g_0}{\partial U_0} \\
&= \ip{J_\lambda''(U_0)w + \mathcal N}{\partial U_0} + \ip{\mathcal B\gamma}{\partial w} \\
&= \ip{\partial g_0}{w} + \ip{\mathcal N}{\partial U_0} + \gamma \cdot \bigl(\partial\zeta - (\partial\mathcal B^*)w\bigr).
\end{align*}
Since $P \mapsto U_0^{q - 2}$ is $C^1$ into $L^\infty(\R^n)$ by \eqref{eq:tail}, the map $P \mapsto \mathcal N$ is $C^1$ into $H^*$, and hence $\partial E_w$ is $C^1$.
Differentiating $\partial E_w$ once more and comparing $|w|$ with $U_0/2$, we obtain the pointwise bound
\[
|\mathcal N\,\partial U_0| + |\mathcal N\,\partial'\partial U_0| + |(\partial'\mathcal N)\,\partial U_0|
\le C_N\bigl(|w|^2 + |w||\partial' w|\bigr).
\]
Using the $O_N(e^{-\tau D})$ estimates above, we obtain
\[
|\partial E_w| + |\partial'\partial E_w| \le C_N e^{-2\tau D}.
\]
Since $2\tau > 1 + \eta_0$, this completes the proof of \eqref{eq:finite}.

\smallskip\noindent\emph{Step 4. Derivatives in $\lambda$.}
Fix $P$.
By Lemma~\ref{lem:uniform}, $(U, \gamma)$ is $C^1$ in $\lambda$ into $X_{\omega_P} \times \R^{nl}$ and $H \times \R^{nl}$, so $\partial_\lambda U \in X_{\omega_0} \cap H$ and $\mathcal B^*(\partial_\lambda U) = 0$.
As in Lemma~\ref{lem:freeze}, from $\|w\|_2 \le C_N e^{-\tau D}$ and \eqref{eq:tail}, we obtain
\[
\partial_\lambda F_\lambda(P) = \frac{1}{2}\int U^2\dd x = l M'(\lambda) + O_N(e^{-D/2}).
\]
Hence $F_\lambda(P)$ is $C^2$ in $\lambda$ with $\partial_\lambda^2 F_\lambda(P) = \int U\,\partial_\lambda U\dd x$.
Differentiating \eqref{eq:kkt} in $\lambda$, we obtain
\[
J_\lambda''(U)(\partial_\lambda U) - \mathcal B(\partial_\lambda\gamma) = -U,
\qquad
\mathcal B^*(\partial_\lambda U) = 0.
\]
Since $\|\omega_0 U\|_\infty \le C$, we deduce from \eqref{eq:linU} that $\|\partial_\lambda U\|_H \le C_N$, and hence $|\partial_\lambda^2 F_\lambda(P)| \le C_N$.
\end{proof}

\section{Upper energy bound}\label{sec:scale}

In this section we construct the initial family $\mathcal A_k$ of circular peak configurations and establish the upper energy bound, starting with two general estimates also used in Section~\ref{sec:fast}.
Since $Y \to W$ in $H$ as $r_0 \to \infty$ and
\[
J_1''(W)[W, W] = (2 - q)\int W^q \dd x < 0,
\]
we fix $r_0 > 0$ large so that $J_1''(W)[Y, Y] < 0$.
We then fix $\varepsilon_0 \in (0, 1]$ small, depending on $r_0$ and satisfying $\sqrt{1 + \varepsilon_0} \le 1 + \eta_0/2$, and $D_0 > 0$ large so that Section~\ref{sec:kkt} holds.

\begin{lemma}\label{lem:chord}
There exist $b_0 \in (0, 1]$ small and $D_* \ge D_0$ large such that for every measurable $1 \le B \le 1 + \varepsilon_0$, every finite $P \subset \R^n$ with $D(P) \ge D_*$, and every $f = U_{B, P} + \sum_{P_i \in P} b_i Y_i$ with $|b_i| \le b_0$,
\begin{equation}\label{eq:amp}
J_B(f) \le F_B(P) - c\sum_{P_i \in P} b_i^2.
\end{equation}
Moreover, for every $\lambda \in [1, 1 + \varepsilon_0]$, the function $I_\lambda$ is strictly decreasing on $[D_*, \infty)$, and whenever $S \subset \R^n$ is nonempty and $P_i \notin S$ is an endpoint of a shortest pair in $S \cup \{P_i\}$ with $s = D(S \cup \{P_i\}) \ge D_*$,
\begin{equation}\label{eq:delete}
\Delta_i F_\lambda(S) \le M(\lambda) - \frac{1}{2} I_\lambda(s).
\end{equation}
\end{lemma}

\begin{proof}
Since $Y$ is radial, $\partial_j W$ is odd, and the $Y_i$ have disjoint supports, from \eqref{eq:kkt} we have
\[
\partial_{b_i} J_B(f)\big|_{b = 0} = J_B'(U_{B, P})[Y_i] = 0,
\qquad
\partial_{b_i}\partial_{b_l} J_B(f) = 0 \quad \text{for } i \ne l.
\]
By Lemma~\ref{lem:uniform} and \eqref{eq:packing}, $\|U_{B, P} - W_{P_i}\|_{L^\infty(\supp Y_i)}$ is small when $\varepsilon_0$ is small and $D_*$ is large.
Since $J_1''(W)[Y, Y] < 0$, for $b_0$ small we have
\[
\partial_{b_i}^2 J_B(f) = \int \bigl(|\nabla Y_i|^2 + B Y_i^2 - (q - 1)f^{q - 2} Y_i^2\bigr)\dd x \le -2c,
\]
and integrating along the segment from $0$ to $b$, we obtain \eqref{eq:amp}.

For \eqref{eq:delete}, set $S' = S \cap B_{10 s}(P_i)$.
The disjoint balls $B_{s/2}(P_p)$ for $P_p \in S' \cup \{P_i\}$ lie inside $B_{21 s/2}(P_i)$, so $|S' \cup \{P_i\}| \le 21^n$, and $S'$ contains a point at distance $s$ from $P_i$.
By Lemmas~\ref{lem:mix} and~\ref{lem:finite} with $N = 21^n$, we obtain
\[
\Delta_i F_\lambda(S)
= M(\lambda) - \sum_{P_p \in S'} I_\lambda(|P_i - P_p|) + O\bigl(e^{-(1 + \eta_0)s} + e^{-15 s/2}\bigr).
\]
By \eqref{eq:I}, $I_\lambda$ is strictly decreasing on $[D_*, \infty)$ for large $D_*$.
Since $\sqrt{\lambda} \le 1 + \eta_0/2$ and $15/2 > 1 + \eta_0$, we have $e^{-(1 + \eta_0)s} \le e^{-(\eta_0/2)s} e^{-\sqrt{\lambda}\,s}$, so the remainder is at most $I_\lambda(s)/2$ for large $D_*$.
Dropping the remaining positive terms in the sum, we deduce \eqref{eq:delete}.
\end{proof}

From now on we assume \ref{h:V} with $\beta+\theta\ge1$.
We first consider the case $0<\beta<1$, leaving the case $\beta\ge1$ to Section~\ref{sec:fast}.
Set $c_V = a M'(1) = (a/2)\int W^2\dd x > 0$, and fix integers $L > 20/\beta$ and $J_0 \ge 4L$.

Locally, a large circle of peaks looks like a straight one-dimensional chain.
To capture the energy change when appending a peak to $J_0$ predecessors with gaps $z = (z_1, \dots, z_{J_0})$ satisfying $z_j \ge D_0$, set $x_j = (z_1 + \dots + z_j)e_1$, $z_* = \min_{1 \le j \le J_0} z_j$, and define
\[
\mathcal H_\lambda(z) = F_\lambda(\{0, x_1, \dots, x_{J_0}\}) - F_\lambda(\{x_1, \dots, x_{J_0}\}),
\qquad
h_\lambda(s) = \mathcal H_\lambda(s, \dots, s).
\]
In $\mathcal H_\lambda(z)$, all interactions among $x_1, \dots, x_{J_0}$ cancel, while the terms $I_\lambda(|x_j|)$ for $j \ge 2$ satisfy $|x_j| \ge 2z_*$ and have $C^2$ norm $O(e^{-(1 + \eta_0)z_*})$ by \eqref{eq:I}, since $\eta_0 < 1$.
Hence, by Lemma~\ref{lem:finite} with $N = J_0 + 1$, we have, uniformly for $\lambda \in [1, 1 + \varepsilon_0]$,
\begin{equation}\label{eq:chain}
\mathcal H_\lambda(z) = M(\lambda) - I_\lambda(z_1) + E_\lambda(z),
\qquad
\sum_{|\alpha| \le 2} |D_z^\alpha E_\lambda(z)| \le C e^{-(1 + \eta_0)z_*},
\end{equation}
together with the uniform bounds as $s \to \infty$,
\begin{equation}\label{eq:derh}
\partial_\lambda h_\lambda(s) = M'(\lambda) + o(1),
\qquad
|\partial_\lambda^2 h_\lambda(s)| \le C.
\end{equation}

Choose $\xi \in (1/2, 1)$ close to $1$ and $\varepsilon_* > 0$ small so that
\[
\xi\beta < \beta - \varepsilon_* < \beta + \varepsilon_* < (1 + \eta_0)\xi\beta.
\]
For large real $k$, set
\[
\kappa_k = 2\sin\frac{\pi}{k},
\qquad
\lambda(k, s) = 1 + a\biggl(\frac{\kappa_k}{s}\biggr)^\beta,
\qquad
\mathcal I_k = \bigl[(\beta - \varepsilon_*)\log k,\, (\beta + \varepsilon_*)\log k\bigr].
\]
For integer $k$ and $s \in \mathcal I_k$, a circle centered at the origin containing $k$ equally spaced points at chord distance $s$ has radius $s/\kappa_k$, and $B_*$ equals $\lambda(k, s)$ there.
Define the model excess energy
\begin{equation}\label{eq:model}
b(k) = \max_{s \in \mathcal I_k} k\bigl(h_{\lambda(k, s)}(s) - m\bigr),
\end{equation}
which is attained by the joint continuity of $(s, \lambda) \mapsto h_\lambda(s)$ from Lemma~\ref{lem:uniform}.
Let $d = d_k$ denote any maximizer in \eqref{eq:model}, and set $r = d/\kappa_k$, $\lambda_* = 1 + a r^{-\beta}$, and $C_k = km + b(k) = k h_{\lambda_*}(d)$.

\begin{lemma}\label{lem:step}
Uniformly over the choice of maximizer $d$ in \eqref{eq:model}, as $k \to \infty$,
\begin{equation}\label{eq:optimum}
d \sim \beta \log k,
\qquad
I_{\lambda_*}(d) = o(r^{-\beta}),
\qquad
b(k) \sim c_V k r^{-\beta} \to \infty.
\end{equation}
For any fixed $A_0 > 0$, uniformly for real $0 \le j \le A_0(k\log k)^\beta$,
\begin{equation}\label{eq:step}
b(k + j) - b(k) = (1 - \beta)c_V \biggl(\frac{2\pi}{\beta}\biggr)^\beta \frac{j}{(k\log k)^\beta} + o(1).
\end{equation}
Moreover, at either endpoint of $\mathcal I_k$, the quantity maximized in \eqref{eq:model} falls below $b(k)$ by at least $c k r^{-\beta}$.
\end{lemma}

\begin{proof}
For $s \in \mathcal I_k$, we have $\lambda(k, s) - 1 = O((k\log k)^{-\beta})$ and $(\lambda(k, s) - 1)s = o(1)$, so by \eqref{eq:I} we get $e^{-\sqrt{\lambda}\,s} = (1 + o(1))e^{-s}$ and $e^{-(1 + \eta_0)s} = o(I_{\lambda(k, s)}(s))$.
Since $M'(1) = c_V/a$, expanding $M(\lambda)$ in \eqref{eq:chain}, we obtain
\[
h_{\lambda(k, s)}(s) - m = c_V (\kappa_k/s)^\beta \bigl(1 + o(1)\bigr) - I_{\lambda(k, s)}(s)\bigl(1 + o(1)\bigr).
\]
Evaluating at $s_* = \beta\log k + (\beta + 2)\log\log k \in \mathcal I_k$, by \eqref{eq:I} we have $I_{\lambda(k, s_*)}(s_*) \le C k^{-\beta}(\log k)^{-\beta - 2 - \nu}$, which is $o((k\log k)^{-\beta})$, and hence
\[
h_{\lambda(k, s_*)}(s_*) - m = c_V\biggl(\frac{2\pi}{\beta}\biggr)^\beta (k\log k)^{-\beta}\bigl(1 + o(1)\bigr).
\]
Fix $\sigma_0 > 0$.
If $s \le (\beta - \sigma_0)\log k$, then $(k\log k)^{-\beta} = o(I_{\lambda(k, s)}(s))$, so $h_{\lambda(k, s)}(s) - m < 0$; if $s \ge (\beta + \sigma_0)\log k$, then $(\kappa_k/s)^\beta \le (1 - c_0)(\kappa_k/s_*)^\beta$ for a constant $c_0 > 0$ while $-I_{\lambda(k, s)}(s) < 0$.
Thus we obtain the endpoint drop and $d \sim \beta\log k$ uniformly in $d$.
Since $r = d/\kappa_k \sim (\beta/(2\pi))k\log k$ and $0 < \beta < 1$, we have $d \sim s_*$, so $c_V(\kappa_k/d)^\beta = c_V(\kappa_k/s_*)^\beta(1 + o(1))$.
From $h_{\lambda_*}(d) \ge h_{\lambda(k, s_*)}(s_*)$, we conclude that $I_{\lambda_*}(d) = o(r^{-\beta})$ and $b(k) \sim c_V k r^{-\beta} \to \infty$, which proves \eqref{eq:optimum}.

To prove \eqref{eq:step}, note that $0 \le j \le A_0(k\log k)^\beta = o(k)$, so both $d_k$ and $d_{k + j}$ lie in $\mathcal I_k \cap \mathcal I_{k + j}$ for large $k$.
Fix $s \in \{d_k, d_{k + j}\}$ and write $\lambda = \lambda(t, s)$ for $t \in [k, k + j]$.
Since $\partial_t\lambda = -\beta(\lambda - 1)(\pi/t^2)\cot(\pi/t)$, we compute
\[
\frac{\partial}{\partial t}\bigl[t\bigl(h_\lambda(s) - m\bigr)\bigr]
= h_\lambda(s) - m - \beta(\lambda - 1)\frac{\pi}{t}\cot\biggl(\frac{\pi}{t}\biggr)\partial_\lambda h_\lambda(s).
\]
Since $s(\lambda - 1) = o(1)$, we have
\[
I_{\lambda(t, s)}(s) = (1 + o(1))I_{\lambda(k, s)}(s) \qquad \text{on } [k, k + j],
\]
so by \eqref{eq:optimum} both $I_{\lambda(t, s)}(s)$ and $|E_{\lambda(t, s)}(s, \dots, s)|$ are $o((k\log k)^{-\beta})$.
Using $(\pi/t)\cot(\pi/t) = 1 + O(t^{-2})$, \eqref{eq:chain}, and \eqref{eq:derh}, we get
\[
\frac{\partial}{\partial t}\bigl[t\bigl(h_\lambda(s) - m\bigr)\bigr]
= (1 - \beta)c_V\biggl(\frac{2\pi}{\beta}\biggr)^\beta (k\log k)^{-\beta}\bigl(1 + o(1)\bigr)
\]
uniformly on $[k, k + j]$.
Integrating over $[k, k + j]$ at $s = d_k$ and $s = d_{k + j}$, we obtain the matching lower and upper bounds in \eqref{eq:step}.
\end{proof}

\begin{definition}\label{def:trial}
For a large integer $k$, let $\mathcal A_k$ be the compact space of pairs $(P, b)$, where $P = \{P_1, \dots, P_k\}$ is an unordered set on a circle of radius $\rho$ centered at $0$ in a linear two-plane $F \subset \R^n$, taking $F = \R^2$ when $n = 2$, and $b = (b_1, \dots, b_k) \in \R^k$ is transformed jointly with $P$ under relabeling, subject to
\[
D(P) \ge D_*,
\qquad
|b_i| \le b_0 \quad \text{for } 1 \le i \le k,
\qquad
\delta := \frac{2\pi\rho}{k} \in \mathcal I_k.
\]
Its boundary $\partial\mathcal A_k$ is the locus where at least one inequality is an equality, and $\Int\mathcal A_k$ is a smooth manifold, as verified in Section~\ref{sec:gains}.
Define $f : \mathcal A_k \to H$ by $f(P, b) = U_{B_*, P} + \sum_{i = 1}^k b_i Y_i$, which is continuous by Lemma~\ref{lem:uniform}.
\end{definition}

\begin{proposition}\label{prop:trial}
There exists $c > 0$ independent of $k$ such that, for all sufficiently large $k$,
\[
\sup_{\mathcal A_k} J(f) \le C_k + o(1),
\qquad
\sup_{\partial\mathcal A_k} J(f) \le C_k - c.
\]
\end{proposition}

\begin{proof}
\emph{Step 1. Amplitude reduction and short chords.}
Let $(P, b) \in \mathcal A_k$ and $f = f(P, b)$.
Set $\lambda = 1 + a\rho^{-\beta} = B_*(P_i)$ and note that $\rho = k\delta/(2\pi) \asymp k\log k \asymp r$.
By \eqref{eq:amp}, \eqref{eq:physical}, and a telescoping sum of \eqref{eq:freeze}, whose total error is $O(k\rho^{-1 - \beta}) = o(1)$, we obtain
\[
J(f) \le F_\lambda(P) - c\sum_{i = 1}^k b_i^2 + o(1).
\]
Put $d_- = \xi\beta\log k$, and repeatedly delete one endpoint of a shortest chord while its length is strictly less than $d_-$.
Let $s_1, \dots, s_l \in [D_*, d_-)$ be the deleted shortest chords and $P_{\mathrm{rem}}$ the remaining $k_0 = k - l \ge 1$ points, so $D(P_{\mathrm{rem}}) \ge d_-$.
Since $\delta - d_- \ge (\beta - \varepsilon_* - \xi\beta)\log k$ and $I_\lambda$ decreases on $[D_*, \infty)$, by \eqref{eq:I} we have $\delta I_\lambda(\delta) = o(I_\lambda(s))$ uniformly for $D_* \le s < d_-$.

\smallskip\noindent\emph{Step 2. Straightening $P_{\mathrm{rem}}$.}
Assume first that $k_0 > 2J_0 + 1$, and write $P_{\mathrm{rem}} = \{P_1, \dots, P_{k_0}\}$ in cyclic order around the circle with incoming arc lengths $z_1, \dots, z_{k_0} \ge d_-$ indexed modulo $k_0$, summing to $2\pi\rho = k\delta$.
We claim that
\begin{equation}\label{eq:arcs}
F_\lambda(P_{\mathrm{rem}}) = \sum_{i = 1}^{k_0} \mathcal H_\lambda(z_i, z_{i - 1}, \dots, z_{i - J_0 + 1}) + o(1).
\end{equation}
We write $F_\lambda(P_{\mathrm{rem}}) = \sum_{i = 1}^{k_0} \Delta_i F_\lambda(S_i)$ with $S_i = \{P_1, \dots, P_{i - 1}\}$.
Since $\sin u \ge (2/\pi)u$ on $[0, \pi/2]$, points at cyclic distance $j$ have chord at least $(2/\pi)\min\{j, k_0 - j\}\,d_-$.
As $J_0 \ge 4L > 80/\beta$ and $\xi > 1/2$, by Lemma~\ref{lem:mix} we drop points beyond $J_0$ steps and adjust the $O(J_0^2)$ cut pairs with total error $o(1)$.
Among the $J_0$ predecessors, we keep only the $l_i$ points with arc $s^{(j)} = z_i + \dots + z_{i - j + 1} \le 2Ld$.
Each dropped point has chord at least $(2/\pi)\min\{2Ld, J_0 d_-\}$ and chain distance $s^{(j)} > 2Ld$, so by Lemma~\ref{lem:mix} both sides of \eqref{eq:arcs} change by $o(1)$.

In tangent coordinates at the $i$-th site with backward unit tangent $e_1$, the unit-speed arc $\gamma(s)$ has curvature $1/\rho$, so each retained point $p_j = \gamma(s^{(j)})$ satisfies
\[
|p_j - s^{(j)} e_1| \le \frac{(s^{(j)})^2}{2\rho} \le \frac{2 L^2 d^2}{\rho} = o(1).
\]
Along the linear homotopy $p_j(t) = (1 - t)p_j + t s^{(j)} e_1$ for $0 \le t \le 1$, all pairs remain at distance at least $d_- - o(1) \ge D_0$, and the center gradients are $O(e^{-c d_-})$ by \eqref{eq:I} and Lemma~\ref{lem:finite}.
Hence the total straightening error is $O(k e^{-c d_-} d^2/\rho) = o(1)$, which proves \eqref{eq:arcs}.

\smallskip\noindent\emph{Step 3. Convexity and boundary drop.}
Put $\psi(y) = \min\{y^2, |y|\}$ and $\bar\delta = (\delta, \dots, \delta) \in \R^{J_0}$.
By \eqref{eq:I}, $I_\lambda$ is strictly convex on $[d_-, \infty)$ with $I_\lambda''(u) \ge c I_\lambda(\delta)$ for $|u - \delta| \le 1$; integrating and extending linearly on the outer rays, we obtain
\[
I_\lambda(t) - I_\lambda(\delta) - I_\lambda'(\delta)(t - \delta) \ge c I_\lambda(\delta)\psi(t - \delta)
\qquad \text{for all } t \ge d_-.
\]
For the remainder $E_\lambda$ in \eqref{eq:chain}, we apply the second-derivative bound when $\max_j |z_j - \delta| \le 1$, and otherwise the mean value theorem using $|z - \bar\delta| \le C\sum_{j = 1}^{J_0} \psi(z_j - \delta)$.
In both cases, for every $z \in [d_-, \infty)^{J_0}$,
\[
\bigl|E_\lambda(z) - E_\lambda(\bar\delta) - \nabla E_\lambda(\bar\delta) \cdot (z - \bar\delta)\bigr|
\le C e^{-(1 + \eta_0)d_-} \sum_{j = 1}^{J_0} \psi(z_j - \delta).
\]
Since $\beta + \varepsilon_* < (1 + \eta_0)\xi\beta$ and $\sqrt{\lambda}\,\delta = \delta + o(1)$, by \eqref{eq:I} we have $e^{-(1 + \eta_0)d_-} = o(I_\lambda(\delta))$.
Summing \eqref{eq:arcs} over $i = 1, \dots, k_0$ by cyclic invariance, we absorb the $E_\lambda$ remainder into the convexity term from $-I_\lambda$.
Since $\sum_{i = 1}^{k_0} z_i = k\delta$, we have $\sum_{i = 1}^{k_0}(z_{i - j + 1} - \delta) = l\delta$, so by \eqref{eq:chain} and \eqref{eq:I} the linear terms sum to $l\delta\,\partial_s h_\lambda(\delta) = O(l\delta I_\lambda(\delta))$, and we obtain
\[
F_\lambda(P_{\mathrm{rem}}) \le k_0 h_\lambda(\delta) + C l\delta I_\lambda(\delta) + o(1).
\]
If $k_0 \le 2J_0 + 1$, then by Lemma~\ref{lem:finite} with $N = 2J_0 + 1$ we have $F_\lambda(P_{\mathrm{rem}}) = k_0 M(\lambda) + o(1)$, and hence $k_0 h_\lambda(\delta) + o(1)$, so the same bound holds.

Reinserting the $l$ deleted points in reverse order via \eqref{eq:delete}, and using $M(\lambda) - h_\lambda(\delta) = O(I_\lambda(\delta))$ together with $\delta I_\lambda(\delta) = o(I_\lambda(s_j))$, we obtain
\begin{align*}
F_\lambda(P)
&\le k_0 h_\lambda(\delta) + l M(\lambda) - \frac{1}{2}\sum_{j = 1}^l I_\lambda(s_j) + C l\delta I_\lambda(\delta) + o(1) \\
&\le k h_\lambda(\delta) - \frac{1}{4}\sum_{j = 1}^l I_\lambda(s_j) + o(1).
\end{align*}
Since $\kappa_k = 2\pi/k + O(k^{-3})$, we have $|\lambda - \lambda(k, \delta)| = O(\rho^{-\beta} k^{-2})$, and by \eqref{eq:derh} we deduce that $k|h_\lambda(\delta) - h_{\lambda(k, \delta)}(\delta)| = o(1)$, whence $J(f) \le C_k + o(1)$ on $\mathcal A_k$.
On $\partial\mathcal A_k$, the upper bound drops by at least $I_\lambda(D_*)/4 \ge c$ when $D(P) = D_*$, by $c b_0^2$ when $\max_i |b_i| = b_0$, and by $c k r^{-\beta}$ when $\delta$ is an endpoint of $\mathcal I_k$ by Lemma~\ref{lem:step}.
\end{proof}

\section{Lower energy bound}\label{sec:spherical-geometry}

In this section we construct a dual family of unordered peak configurations that intersects $\mathcal A_k$ once transversely, from which we obtain the matching lower bound $C_k - o(1)$.
Let $k = k_1 + k_2$, where $k_1 = 2^h$ and $k_2 = 2^\ell$ are powers of two with $k_1, k_2 \ge 2$, and set $\alpha = \pi/k$, $\varepsilon_1 = k^{-10}$, and $\Lambda = \pi - 2\varepsilon_1$; recall $d = 2r\sin\alpha \sim \beta\log k$ from \eqref{eq:model} and Lemma~\ref{lem:step}.
We embed $\sph^n$ in $\R^n\times\R$, using the last coordinate $t_i$ to modulate the radial position of the $i$-th peak.
In Section~\ref{sec:fast} we use only the equatorial part of the construction with $k_1=k_2=k/2$.

\subsection{The spherical family}\label{sec:gains}

Fix unit vectors $u_1,u_2\in\R^n$ meeting at angle $\pi-\varepsilon_1$, and take two perfect binary trees $\mathcal T_1$ and $\mathcal T_2$ with $k_1$ and $k_2$ leaves, respectively, as in the recursive splittings of \cite{KV}.
We order the children at each vertex for the construction and take automorphisms of the underlying rooted trees.
Choose $\alpha_1 > 1$ with $(1 - \beta)\alpha_1^2 < 1$ and $\alpha_2 \in (-1/2,\, -(1 - \beta)\alpha_1^2/2)$, and define
\[
p(t) = 1 + \alpha_1 t + \alpha_2 t^2,
\qquad
g(t) = (1 - t^2)^{1/2},
\qquad
w(t) = \frac{g(t)}{p(t)}.
\]
Fix $\sigma \in (0, 1/2)$ sufficiently small, independently of $k$, so that $p$ is positive and strictly increasing on $[-\sigma, \sigma]$.
Here $\alpha_1 > 1$ makes radial displacement dominate spherical tilt in pairwise distances, while choosing $\alpha_1$ close to $1$ allows $\alpha_2$ to produce strict quadratic gains in both $-\overline w$ and $\overline{p^{-\beta}}$ below.

\begin{definition}\label{def:dual}
Consider parameters consisting of:
\begin{itemize}[leftmargin=1.6em, itemsep=1pt, topsep=2pt]
\item leaf widths $a_1, \dots, a_k \in (\alpha/2, 2\alpha)$ summing to $\Lambda$, with $s_v$ denoting the sum of descendant leaf widths at each vertex $v$, and $S_1, S_2$ the root widths, so $s_v = s_{v_-} + s_{v_+}$ and $S_1 + S_2 = \Lambda$;
\item a tilt $\tau \in (-\pi/4, \pi/4)$, defining the root points $X_1 = (\cos\tau\,u_1, \sin\tau)$ and $X_2 = (\cos\tau\,u_2, -\sin\tau)$ on $\sph^n$;
\item a unit tangent vector $\nu_v \in T_{\zeta_v}\sph^n$ at each internal vertex $v$, defining $\zeta_v \in \sph^n$ recursively from $\zeta_v = X_j$ at root $j$ by
\begin{equation}\label{eq:geo-split}
\zeta_{v_-} = \cos s_{v_+}\,\zeta_v + \sin s_{v_+}\,\nu_v,
\qquad
\zeta_{v_+} = \cos s_{v_-}\,\zeta_v - \sin s_{v_-}\,\nu_v.
\end{equation}
\end{itemize}
Restrict to the open set where every leaf $\zeta_i = (g(t_i)\omega_i, t_i)$ satisfies $|t_i| < \sigma$ with $\omega_i \in \sph^{n - 1}$, and divide by $\operatorname{Aut}(\mathcal T_1) \times \operatorname{Aut}(\mathcal T_2)$, where swapping the child subtrees at $v$ permutes their descendant leaf widths and sends $\nu_v$ to $-\nu_v$.
Denote this quotient by $\mathcal Y_k$, and let $\overline{\mathcal Y}_k$ be the compact quotient given by $a_i \in [\alpha/2, 2\alpha]$, $|\tau| \le \pi/4$, and $|t_i| \le \sigma$.
For each leaf $i$, define its physical center $Q_i \in \R^n$ and width residual $H_i \in \R$ by
\begin{equation}\label{eq:geo-width}
Q_i = r p(t_i)\omega_i,
\qquad
H_i = a_i - \Lambda\,\frac{w(t_i)}{\sum_{j = 1}^k w(t_j)}.
\end{equation}
\end{definition}

Let $D_S$ denote spherical distance on $\sph^n$.
From \eqref{eq:geo-split}, we have $\sin s_{v_-}\,\zeta_{v_-} + \sin s_{v_+}\,\zeta_{v_+} = \sin s_v\,\zeta_v$ and $D_S(\zeta_{v_\mp}, \zeta_v) = s_{v_\pm}$.
By induction, for every vertex $v$ and every descendant leaf $i$ of $v$, we have
\begin{equation}\label{eq:geo-mean}
\sum_{i \text{ below } v} \sin a_i\,\zeta_i = \sin s_v\,\zeta_v,
\qquad
D_S(\zeta_i, \zeta_v) \le s_v - a_i.
\end{equation}
Since $0 < s_v < \Lambda < \pi$, we have $D_S(\zeta_{v_-}, \zeta_{v_+}) = s_v$.
At the roots, we have
\[
X_1 \cdot X_2 = -\cos\varepsilon_1 - \sin^2\tau\,(1 - \cos\varepsilon_1) \le -\cos\varepsilon_1 = \cos(\pi - \varepsilon_1),
\]
and hence
\[
D_S(X_1, X_2) \ge \pi - \varepsilon_1 > \Lambda = S_1 + S_2.
\]
Applying \eqref{eq:geo-mean} and the triangle inequality either at the first common ancestor of $i$ and $j$ or at $(X_1, X_2)$, we obtain
\begin{equation}\label{eq:geo-separated}
D_S(\zeta_i, \zeta_j) \ge a_i + a_j
\qquad \text{for all } i \ne j.
\end{equation}

Before taking the quotient, the parameters form an open subset of a smooth iterated unit-sphere bundle over the width simplex times $(-\pi/4, \pi/4)$, with $k - 2$ fiber spheres of dimension $n - 1$.
Since $\operatorname{Aut}(\mathcal T_1) \times \operatorname{Aut}(\mathcal T_2)$ is finite, acts faithfully on leaves, and preserves distinctness by \eqref{eq:geo-separated}, its action is smooth, proper, and free on a neighborhood of $\overline{\mathcal Y}_k$.
By the quotient manifold theorem \cite{Lee}, $\mathcal Y_k$ is a smooth manifold of dimension
\[
\dim\mathcal Y_k = (k - 1) + 1 + (k - 2)(n - 1) = k + (k - 2)(n - 1),
\]
equal to $2k - 2$ when $n = 2$.

For $k \ge 3$, the centers $P_1, \dots, P_k$ of Definition~\ref{def:trial} determine their two-plane $F$ in the Grassmannian of dimension $2(n - 2)$, a single point when $n = 2$, so $\Int\mathcal A_k$ is a smooth manifold of dimension $2(n - 2) + 2k + 1$.
Ignoring the $k$ amplitudes, we have
\[
\bigl(2(n - 2) + k + 1\bigr) + \dim\mathcal Y_k = kn + k - 1,
\]
which matches the $kn$ equations $P_i = Q_i$ and the $k - 1$ independent zero-sum equations $H_i = 0$.

\begin{lemma}\label{lem:coincidence}
For any powers of two $k_1, k_2 \ge 2$ with $k = k_1 + k_2$ sufficiently large, the system $H_i(y) = 0$ and $P_i = Q_i(y)$ for $(P, 0) \in \mathcal A_k$ and $y \in \overline{\mathcal Y}_k$ has a unique solution up to leaf relabelings and $\operatorname{Aut}(\mathcal T_1) \times \operatorname{Aut}(\mathcal T_2)$, which is strictly interior and transverse in local coordinates.
Let $\mathcal K_k$ be the equatorial submanifold defined by $a_i=\Lambda/k$, $\tau=0$, and $\nu_v\in T_{\zeta_v}\sph^{n-1}$.
For $y\in\mathcal K_k$ and an unordered configuration of distinct unit vectors $\{\vartheta_i\}$ in a variable two-plane $F\subset\R^n$, the equations $\vartheta_i=\omega_i(y)$ likewise have a unique transverse solution up to relabeling.
\end{lemma}

\begin{proof}
Suppose $\{P_i\} = \{Q_i\}$ and $H_i = 0$.
Then $r p(t_i) = \rho$ for all $i$, so by strict monotonicity of $p$ we have $t_i = t$ for a common $t$.
Taking the last coordinate of \eqref{eq:geo-mean} at the two roots, we obtain
\[
t \sum_{i \text{ in } \mathcal T_1} \sin a_i = \sin S_1 \sin\tau,
\qquad
t \sum_{i \text{ in } \mathcal T_2} \sin a_i = -\sin S_2 \sin\tau.
\]
Since every $\sin a_i$ and $\sin S_j$ is positive, $t = \tau = 0$, whence $\rho = r$ and $a_i = \Lambda/k =: a_*$.
From the horizontal components of \eqref{eq:geo-mean}, we get
\[
\sin S_j\,u_j = \sum_{i \text{ in } \mathcal T_j} \sin a_*\,\omega_i \in F
\qquad \text{for } j = 1, 2,
\]
so $F = \operatorname{span}\{u_1, u_2\}$ since $u_1$ and $u_2$ meet at angle $\pi - \varepsilon_1 \in (0, \pi)$.
Hence $\zeta_i = (\omega_i, 0) \in F \times \{0\}$ for all $i$, and by \eqref{eq:geo-split} and \eqref{eq:geo-mean} we deduce that $\zeta_v \in (F \times \{0\}) \cap \sph^n$ and $\nu_v \in F \times \{0\}$ at every vertex $v$; conversely, every sign choice of the two unit tangents is a solution.
Since the two child subtrees at each vertex are isomorphic and all leaf widths are equal, swapping children successively from the roots down places all sign choices in a single orbit.
By \eqref{eq:geo-separated} we have
\[
D(P) \ge 2r\sin(\Lambda/k) \sim d > D_*
\]
and $2\pi r/k = d(1 + O(k^{-2})) \in \Int\mathcal I_k$, so the solution is strictly interior.

For transversality, write primes for a tangent vector in the kernel.
From $\rho' = r\alpha_1 t_i'$ we have $t_i' = t'$ for all $i$, and differentiating the vertical identities at $t = \tau = 0$, we obtain
\[
k_1 \sin a_*\,t' = \sin S_1\,\tau',
\qquad
k_2 \sin a_*\,t' = -\sin S_2\,\tau',
\]
so $t' = \tau' = \rho' = 0$ and $a_i' = 0$.
Represent the variation of $F$ by a linear map $\mathcal M_0 : F \to F^\perp$, zero when $n = 2$.
For $n \ge 3$, projecting the differentiated horizontal identities onto $F^\perp$, we get $\sin S_j\,\mathcal M_0 u_j = 0$ for $j = 1, 2$, and hence $\mathcal M_0 = 0$; in all dimensions, we then deduce from \eqref{eq:geo-mean} that $\zeta_v' \in F \times \{0\}$ while $X_1' = X_2' = 0$.
Whenever $\zeta_v' = 0$, differentiating \eqref{eq:geo-split} with $|\nu_v|^2 = 1$ and $\nu_v \cdot \zeta_v = 0$, we obtain
\[
\nu_v' \in (F \times \{0\}) \cap \operatorname{span}\{\zeta_v, \nu_v\}^\perp = \{0\},
\]
and hence $\zeta_{v_-}' = \zeta_{v_+}' = 0$.
By induction down both trees, all vertex variations vanish, fixing all circle angles.
The equatorial manifold $\mathcal K_k$ is a smooth compact quotient of dimension $(k-2)(n-2)$, reducing to a point when $n=2$.
Since $2(n-2)+k+(k-2)(n-2)=k(n-1)$, the same argument for the horizontal components alone proves the equatorial assertion.
\end{proof}

From now until the end of Section~\ref{sec:spherical-geometry}, assume $k_2 \to \infty$ and $k_2 = o(k)$.
For a leaf tuple $(f_1, \dots, f_k)$, write $\overline f$ for its arithmetic mean, and put $D_{ij} = |Q_i - Q_j|$, $w_i = w(t_i)$, and $T = \overline{t^2}$.

\begin{lemma}\label{lem:geo-basic}
For $\sigma > 0$ sufficiently small and $k$ sufficiently large, every configuration in $\overline{\mathcal Y}_k$ with $H_i = 0$ for $1 \le i \le k$ satisfies $a_i = \alpha(1 + O(\sigma + \varepsilon_1))$ and $|\sin\tau| \le \sigma(1 + o(1))$, so the width and $\tau$ bounds are strict, together with
\begin{equation}\label{eq:geo-gain}
\overline w \le 1 - c T + C k^{-2},
\qquad
\sum_{i = 1}^k |Q_i|^{-\beta} \ge k r^{-\beta}(1 + c T - C k^{-2}),
\end{equation}
and, for all $i \ne j$,
\begin{equation}\label{eq:geo-spacing}
D_{ij} \ge d(1 + c T - C k^{-2}).
\end{equation}
Moreover, if $\max_{1 \le i \le k} |t_i| = \sigma$, then
\begin{equation}\label{eq:geo-boundary}
k T \ge \frac{1}{4}\sigma^2 k_2.
\end{equation}
\end{lemma}

\begin{proof}
\emph{Step 1. Width, tilt, and potential bounds.}
From $H_i = 0$, we have
\[
a_i = (\Lambda/k)w_i/\overline w = \alpha(1 + O(\sigma + \varepsilon_1))
\quad \text{and} \quad
S_2 = O(k_2/k) = o(1).
\]
Taking the last coordinate in \eqref{eq:geo-mean} at $X_2$, we obtain
\[
|\sin\tau| \le \sigma S_2/\sin S_2 = \sigma(1 + o(1)) < \sin(\pi/4).
\]
Summing the last coordinates over both roots and using $S_1 = \pi - S_2 - 2\varepsilon_1$, $\varepsilon_1 = k^{-10}$, and $\sum_{i = 1}^k a_i^3 = O(k^{-2})$, we get
\[
\frac{\Lambda}{\overline w}\,\overline{wt}
= \sum_{i = 1}^k a_i t_i
= \sum_{i = 1}^k \sin a_i\,t_i + O(k^{-2})
= (\sin S_1 - \sin S_2)\sin\tau + O(k^{-2})
= O(k^{-2}),
\]
so $\overline{wt} = O(k^{-2})$.
Expanding $w(t) = g(t)/p(t)$ around $t = 0$, we obtain
\[
w(t) = 1 - \alpha_1 t + \biggl(\alpha_1^2 - \alpha_2 - \frac{1}{2}\biggr)t^2 + O(|t|^3),
\qquad
\overline t = \alpha_1 T + O(\sigma T + k^{-2}).
\]
Substituting $\overline t$ into the expansions of $w$ and $p^{-\beta}$, we have
\begin{align*}
\overline w &= 1 - \biggl(\alpha_2 + \frac{1}{2}\biggr)T + O(\sigma T + k^{-2}), \\
\overline{p^{-\beta}} &= 1 + \beta\biggl(\frac{\beta - 1}{2}\alpha_1^2 - \alpha_2\biggr)T + O(\sigma T + k^{-2}).
\end{align*}
By the choice of $\alpha_2$, both coefficients of $T$ have strict signs, which proves \eqref{eq:geo-gain} for small $\sigma$ and large $k$.

\smallskip\noindent\emph{Step 2. Boundary bound and separation.}
Suppose $|t_i| = \sigma$ for some leaf $i$.
Since $k_1, k_2$ are powers of two with $k_2 \le k_1$, $i$ has an ancestor $v$ with $k_2$ leaves, taking the root if $i$ lies in $\mathcal T_2$.
Since $s_v \le 2 k_2 \alpha$, by \eqref{eq:geo-mean} we have
\[
|t_{i'} - t_i| \le D_S(\zeta_{i'}, \zeta_i) \le 4 k_2 \alpha \le \sigma/2
\]
for every descendant $i'$ of $v$, so $|t_{i'}| \ge \sigma/2$ and $k T \ge k_2(\sigma/2)^2$, which proves \eqref{eq:geo-boundary}.

For small $\sigma$, since $p'(0) = \alpha_1 > 1$, $g'(0) = 0$, and $w(0) = 1$, by continuity of divided differences on $[-\sigma, \sigma]^2$ we obtain
\[
\bigl(p(s) - p(t)\bigr)^2 \ge \frac{(s - t)^2 + \bigl(g(s) - g(t)\bigr)^2}{w(s)w(t)}.
\]
Writing $p_i = p(t_i)$ and $g_i = w_i p_i$, we compare
\begin{align*}
\frac{D_{ij}^2}{r^2} &= (p_i - p_j)^2 + p_i p_j|\omega_i - \omega_j|^2, \\
|\zeta_i - \zeta_j|^2 &= (t_i - t_j)^2 + (g_i - g_j)^2 + g_i g_j|\omega_i - \omega_j|^2.
\end{align*}
Applying \eqref{eq:geo-separated}, we obtain
\begin{equation}\label{eq:geo-chord}
\frac{D_{ij}}{r} \ge \frac{|\zeta_i - \zeta_j|}{\sqrt{w_i w_j}} = \frac{2\sin(D_S(\zeta_i, \zeta_j)/2)}{\sqrt{w_i w_j}} \ge \frac{2\sin((a_i + a_j)/2)}{\sqrt{w_i w_j}}.
\end{equation}
Since $d \le 2\pi r/k$ and $a_i = (\Lambda/k)w_i/\overline w$, it follows that
\[
\frac{D_{ij}}{d} \ge (1 - C k^{-2})\,\frac{\Lambda}{\pi \overline w}\,\frac{w_i + w_j}{2\sqrt{w_i w_j}},
\]
and by the arithmetic--geometric mean inequality and \eqref{eq:geo-gain}, we deduce \eqref{eq:geo-spacing}.
\end{proof}

\subsection{Geometry of nearby peaks}\label{sec:long-geometry}

To prove the lower bound in Section~\ref{sec:dual}, we partition the $k$ leaves into nearly straight chains of step length close to $d$.
We control nearby pairs via spherical branching in Lemma~\ref{lem:nearby}, build vertex-disjoint contact paths in Lemmas~\ref{lem:paths} and~\ref{lem:bend}, and collect all other nearby pairs into a small exceptional set $\mathcal X$ in Lemma~\ref{lem:exception}.

Throughout this subsection, assume $H_i = 0$ for $1 \le i \le k$.
Call an unordered pair $\{i, j\}$ \emph{nearby} if $D_{ij} \le Ld$, and set $E_{ij} = D_S(\zeta_i, \zeta_j) - a_i - a_j \ge 0$.
Since
\[
D_S(\zeta_i, \zeta_j) \le (\pi/2)|\zeta_i - \zeta_j| \le C D_{ij}/r
\]
by \eqref{eq:geo-chord} and $2r\alpha = d(1 + O(k^{-2}))$, we have
\begin{equation}\label{eq:near}
D_{ij} \le Ld \implies 0 \le E_{ij} \le C_L \alpha.
\end{equation}
Call an internal vertex of $\mathcal T_1$ or $\mathcal T_2$ other than either root \emph{ordinary}; since $k_1, k_2 \ge 2$, there are $k - 4$ ordinary vertices.

\begin{lemma}\label{lem:nearby}
For $\sigma > 0$ sufficiently small and $k$ sufficiently large, let $v$ be an ordinary vertex, and let $e = \{i, j\}$ have $i$ below $v_-$, $j$ below $v_+$, and $E_e \le \alpha$.
For any pair $\{i', j'\}$ with $i'$ below $v_-$, $j'$ below $v_+$, and $i' \ne i$, if $s'$ is the step length toward $i'$ at the first divergence vertex $v_0$ of $i$ and $i'$ from $v_-$, then
\begin{equation}\label{eq:long-divergence}
E_{i'j'} \ge 2s' - C E_e,
\end{equation}
with $C$ independent of $L$ and $k$; the same bound holds when $j' \ne j$.
Moreover, at most $C_L$ nearby pairs have their first separation at any given internal vertex, and at most $C_L$ nearby pairs have one leaf in each tree, with $C_L$ independent of $k$.
\end{lemma}

\begin{proof}
Treat an internal vertex $v$ with $(x_1, x_2) = (\zeta_{v_-}, \zeta_{v_+})$, $(A_1, A_2) = (s_{v_-}, s_{v_+})$ and the root pair $(X_1, X_2)$ with $(S_1, S_2)$ as a unified splitting; in both cases $D_S(x_1, x_2) \ge A_1 + A_2$ and $A_1 + A_2 < \pi$.
Fix $\{i, j\}$ with $i$ below $x_1$ and $j$ below $x_2$.
At a vertex $u$ of width $s_u$ along the path from $x_1$ to $i$, put $\psi = D_S(\zeta_u, x_2)$; a child step of length $s$ to distance $\psi'$ has cost $\varrho = \psi' - \psi + s \ge 0$.
Since $D_S(x_1, \zeta_u) \le A_1 - s_u$, from \eqref{eq:geo-mean} and the triangle inequality we obtain
\[
\sum \varrho \le E_{ij},
\qquad
A_2 + s_u \le \psi \le A_2 + s_u + E_{ij}.
\]
For $\sigma$ small and $k$ large, every internal vertex $u$ has opposite child step lengths $s, s' \in [0.49 s_u, 0.51 s_u]$; set $I_u = [\psi - \max\{s, s'\},\, \psi + \max\{s, s'\}]$.
We verify that $\sin t \asymp \sin\psi$ on $I_u$ with absolute constants in two cases.

\smallskip\noindent\emph{Case 1: ordinary vertex.}
Here $A_1 + A_2 \le 0.6\pi$ and $s, s' \le 0.16\pi$, so whenever $E_{ij} \le C_L\alpha$ and $k$ is large, every $t \in I_u$ satisfies $t \le 0.8\pi$.
If $E_{ij} \le \alpha$ or $s_u \ge C_L\alpha$, then $E_{ij} \le A_2 + s_u$, so $t \ge A_2 + 0.49 s_u \ge \psi/5$, and hence $\sin t \asymp \sin\psi$ on $I_u$.

\smallskip\noindent\emph{Case 2: root or virtual splitting.}
Skip the first step on the $x_1$-side, so $s_u \le 0.51 A_1$.
Since $A_1/\alpha, A_2/\alpha \to \infty$ as $k_2 \to \infty$, when $E_{ij} \le C_L\alpha$ and $k$ is large we have $t \ge A_2 + 0.49 s_u \ge 0.4\psi$ and $\pi - \psi > A_1 - s_u - C_L\alpha \ge 0.48 A_1 \ge 0.94 s_u$.
Hence $0.4(\pi - \psi) \le \pi - t \le 1.6(\pi - \psi)$ on $I_u$, so again $\psi \in (0, \pi)$ and $\sin t \asymp \sin\psi$ on $I_u$.

Let $\gamma$ be the angle between the step of length $s$ toward $i$ and the unit tangent toward $x_2$, and let $\varrho' = \widetilde\psi - \psi + s'$ be the cost of the opposite step of length $s'$.
By the spherical cosine rule,
\begin{align*}
\cos(\psi - s) - \cos\psi' &= \sin\psi\sin s\,(1 - \cos\gamma), \\
\cos\widetilde\psi - \cos(\psi + s') &= \sin\psi\sin s'\,(1 - \cos\gamma).
\end{align*}
Since $s, s' \le 0.27\pi$, $s \asymp s'$, and $\sin t \asymp \sin\psi$ on $I_u$, by the mean value theorem we obtain
\[
\varrho \asymp s(1 - \cos\gamma),
\qquad
2s' - \varrho' \asymp s'(1 - \cos\gamma),
\qquad
2s' - \varrho' \le C\varrho \le C E_{ij}.
\]
If $\{i', j'\}$ has $i'$ below $x_1$ diverging from $i$ at $u$ and $j'$ below $x_2$, then $E_{i'j'} \ge \varrho' \ge 2s' - C E_{ij}$.
Taking $u = v_0$, we obtain \eqref{eq:long-divergence}, and swapping $x_1$ and $x_2$ covers $j' \ne j$.

For the nearby-pair bound, partition pairs crossing a splitting by the first step on each side at a root or the virtual splitting, into at most four groups, or one group if ordinary.
If a group contains a nearby pair $\{i, j\}$, then $E_{ij} \le C_L\alpha$ by \eqref{eq:near}.
For any other nearby pair $\{i', j'\}$ in the same group with $i' \ne i$, their divergence vertex $u$ satisfies either
\[
s' \le s_u < C_L\alpha
\quad \text{or} \quad
2s' \le E_{i'j'} + C E_{ij} \le C_L'\alpha,
\]
so $s_u \le C_L''\alpha$.
Thus $i'$ lies in the largest ancestor subtree of $i$ with $O_L(1)$ leaves, and likewise for $j'$, so we obtain at most $C_L$ nearby pairs.
\end{proof}

\begin{definition}\label{def:contact}
An ordinary vertex $v$ is called \emph{saturated} if some unordered pair $e = \{i, j\}$ first separated at $v$ satisfies $D_e \le d + \sqrt{d}$.
\end{definition}

For any nearby pair $\{i,j\}$ and large $k$, we have
\[
D_S(\zeta_i,\zeta_j)=a_i+a_j+E_{ij}\le C_L\alpha<\pi/3.
\]
Retaining $E_{ij}$ in \eqref{eq:geo-chord} and using $\cos z\ge1/2$ on $[0,\pi/3]$, we obtain
\begin{equation}\label{eq:long-defect}
\frac{D_{ij}}{d} \ge 1 + c T +  \frac{c}{\alpha} E_{ij}- C k^{-2}.
\end{equation}
If $D_e \le d + \sqrt{d}$, set $\delta_e = \max\{D_e/d - 1, 0\} + k^{-2}$. 
Then $\delta_e \le d^{-1/2} + k^{-2} = o(1)$, and by \eqref{eq:long-defect} we have $E_e/\alpha \le C\delta_e = o(1)$, so $E_e \le \alpha$ for large $k$.

For any other pair $\{i', j'\}$ first separated at the same ordinary vertex, by \eqref{eq:long-divergence} we have
\[
E_{i'j'} \ge (2 - C\sigma - o(1))\alpha \ge 3\alpha/2
\]
for small $\sigma$ and large $k$.
Assuming $D_{i'j'} \le Ld$, as the bound is trivial otherwise, from \eqref{eq:geo-chord} we obtain
\[
D_{i'j'} \ge d(1 - C k^{-2}) + \frac{3}{4}d\bigl(1 - O(\sigma) - o(1)\bigr) \ge \frac{3}{2}d > d + \sqrt{d}.
\]
Hence the defining pair $e$ at each saturated ordinary vertex is unique.
Let $\mathcal E$ be the set of these chosen edges, let $m_0$ be the number of unsaturated ordinary vertices, so $|\mathcal E| = k - 4 - m_0$, and write $\delta_{ij} = \delta_{\{i, j\}}$ for $\{i, j\} \in \mathcal E$.

\begin{lemma}\label{lem:paths}
For small $\sigma$ and large $k$, the graph $(\{1, \dots, k\}, \mathcal E)$ is a vertex-disjoint union of $m_0 + 4$ paths, allowing isolated leaves.
\end{lemma}

\begin{proof}
The graph is acyclic because every edge lies in $\mathcal T_1$ or $\mathcal T_2$, and any cycle would cross the lowest common ancestor of its leaves at least twice.
Suppose two distinct edges meet at $i$, with $\{i, j\}$ separated at the higher ordinary ancestor $v$ and $\{i', i\}$ at the lower one $v_0$.
Then $v_0$ lies in the child subtree of $v$ containing $i$, and $\{i', j\}$ is first separated at $v$.
Combining \eqref{eq:long-divergence} with the triangle inequality for $D_S$ through $\zeta_i$, we obtain
\begin{equation}\label{eq:long-opposite-aux}
2s' - C E_{ij} \le E_{i'j} \le 2a_i + E_{i'i} + E_{ij},
\end{equation}
where $s'$ is the width of the child of $v_0$ containing $i$, which by \eqref{eq:geo-split} is the step length toward $i'$ at $v_0$.
If that child had at least two leaves, then $2s' \ge 4(1 - O(\sigma + \varepsilon_1))\alpha$, contradicting \eqref{eq:long-opposite-aux} since $E_{i'i}, E_{ij} = o(\alpha)$.
Hence $s' = a_i$, and $i'$ is the unique sibling of $i$ under $v_0$.
Thus every leaf has degree at most $2$, leaving $k - |\mathcal E| = m_0 + 4$ path components.
\end{proof}

\begin{lemma}\label{lem:bend}
If $\{i', i\}$ and $\{i, j\}$ are distinct edges of $\mathcal E$ sharing a leaf $i$, then
\[
|Q_{i'} + Q_j - 2Q_i|^2 \le C d^2(\delta_{i'i} + \delta_{ij}).
\]
Moreover, for any fixed integer $N \ge 1$, let $i_0, \dots, i_l$ be a subpath in $\mathcal E$ with $1 \le l \le N$, set $e_* = (Q_{i_1} - Q_{i_0})/|Q_{i_1} - Q_{i_0}|$, and write $(Q_{i_j} - Q_{i_0})/d = (j + \ell_j)e_* + z_j$ with $z_j \perp e_*$ for $0 \le j \le l$.
With $\Delta = \delta_{i_0 i_1} + \dots + \delta_{i_{l - 1} i_l} = o(1)$,
\begin{equation}\label{eq:long-straight}
\max_{0 \le j \le l}\bigl(|\ell_j| + |z_j|^2\bigr) \le C_N \Delta,
\qquad
\biggl|\frac{|Q_{i_l} - Q_{i_0}|}{d} - l\biggr| \le C_N \Delta.
\end{equation}
\end{lemma}

\begin{proof}
Assuming $\{i, j\}$ is separated at the higher ordinary vertex, from the proof of Lemma~\ref{lem:paths} we have $s' = a_i$, and by \eqref{eq:long-opposite-aux} we get $D_S(\zeta_{i'}, \zeta_j) \ge d_1 + d_2 - C E_{ij}$, where $d_1 = a_{i'} + a_i$ and $d_2 = a_i + a_j$.
Since $|t_{i'} - t_j| \le D_S(\zeta_{i'}, \zeta_j) = O(\alpha)$, from \eqref{eq:geo-width} we have $|d_1 - d_2| \le C\alpha^2$.
From
\[
|\zeta - \zeta'|^2 = D_S(\zeta, \zeta')^2 + O(\alpha^4),
\qquad
\max\{u_1 - u_2, 0\}^2 \ge u_1^2 - 2u_1 u_2,
\]
and the parallelogram identity, we obtain
\begin{align*}
|\zeta_{i'} + \zeta_j - 2\zeta_i|^2
&= 2|\zeta_{i'} - \zeta_i|^2 + 2|\zeta_j - \zeta_i|^2 - |\zeta_{i'} - \zeta_j|^2 \\
&\le (d_1 - d_2)^2 + C\alpha(E_{i'i} + E_{ij}) + C\alpha^4
\le C\alpha^2(\delta_{i'i} + \delta_{ij}).
\end{align*}
Since $\Psi(z, t) = p(t)z/g(t)$ is $C^2$ on $\overline{B_1(0)} \times [-\sigma, \sigma]$ with $Q_i = r\Psi(\zeta_i)$, expanding $\Psi$ to second order around $\zeta_i$ and multiplying by $r$, we obtain the two-edge bound.

For a subpath $i_0, \dots, i_l$, put $y_j = (Q_{i_j} - Q_{i_{j - 1}})/d$ and $\hat y_j = y_j/|y_j|$ for $1 \le j \le l$.
By \eqref{eq:geo-spacing}, the two-edge bound, and the Cauchy--Schwarz inequality, we have
\[
\bigl||y_j| - 1\bigr| \le C\delta_{i_{j - 1} i_j},
\qquad
|\hat y_j - \hat y_{j - 1}| \le 4|y_j - y_{j - 1}|,
\qquad
|\hat y_j - e_*|^2 \le C_N \Delta.
\]
Moreover,
\[
y_j \cdot e_* - 1 = (|y_j| - 1)(\hat y_j \cdot e_*) - \frac{1}{2}|\hat y_j - e_*|^2,
\qquad
\bigl|y_j - (y_j \cdot e_*)e_*\bigr| \le 2|\hat y_j - e_*|.
\]
Summing over $1 \le j \le l'$, we obtain the first inequality in \eqref{eq:long-straight}, and the second follows from
\[
l + \ell_l \le \frac{|Q_{i_l} - Q_{i_0}|}{d} \le \sum_{j = 1}^l |y_j| \le l + C\Delta. \qedhere
\]
\end{proof}

Let $\dist_{\mathcal E}$ denote graph distance in $(\{1, \dots, k\}, \mathcal E)$, equal to $+\infty$ between distinct components.
If $\{i', j'\}$ is a nearby pair first separated at a saturated ordinary vertex $v$ with chosen edge $e = \{i, j\}$ and $i' \ne i$, then by \eqref{eq:near} and \eqref{eq:long-divergence} we have
\[
2s' \le E_{i'j'} + C E_e \le (C_L + C)\alpha,
\]
so the divergence subtree has at most $C_L'$ leaves.
Fix a power of two $B_0 > C_L'$.

\begin{lemma}\label{lem:exception}
For all sufficiently large $k$, there exists a set $\mathcal X$ of unordered pairs of distinct leaves, disjoint from $\mathcal E$, with $|\mathcal X| \le C_L(m_0 + 1)$, such that all but at most $C_L$ pairs $\{i, j\} \in \mathcal X$ satisfy $D_{ij} > d + \sqrt{d}$, and every nearby pair $\{i, j\} \notin \mathcal X$ satisfies $\dist_{\mathcal E}(i, j) \le 2L$.
\end{lemma}

\begin{proof}
Place into $\mathcal X$ all nearby pairs crossing between the two trees, separated at either root, or separated at an unsaturated ordinary vertex.
By Lemma~\ref{lem:nearby}, this adds at most $C_L(m_0 + 3)$ pairs, none in $\mathcal E$, and only the at most $3C_L$ pairs from the first two groups can violate $D_{ij} > d + \sqrt{d}$.

Next, for a saturated ordinary vertex $v$ with chosen edge $e = \{i, j\}$ where $i$ lies below $v_-$ and $j$ below $v_+$, let $\mathcal S_-$ be the largest subtree of the $v_-$-branch containing $i$ with at most $B_0$ leaves, and define $\mathcal S_+$ analogously for $v_+$ and $j$.
By choice of $B_0$, every nearby pair $\{i', j'\}$ first separated at $v$ satisfies $i' \in \mathcal S_-$ and $j' \in \mathcal S_+$.
If every internal vertex of $\mathcal S_\pm$ is saturated, then by induction the edges of $\mathcal E$ in $\mathcal S_\pm$, joined by $e$, form a path on all their leaves of at most $2B_0$ vertices.
Thus $1 \le \dist_{\mathcal E}(i', j') \le 2B_0 - 1$, and by \eqref{eq:long-straight} with $N = 2B_0$ we have, for large $k$,
\[
\dist_{\mathcal E}(i', j') \le D_{i'j'}/d + o(1) \le 2L.
\]

Otherwise, pick an unsaturated internal vertex $v_0$ in $\mathcal S_-$ or $\mathcal S_+$, place into $\mathcal X$ all nearby pairs first separated at $v$ other than $e$, and charge them to $v_0$.
Each added pair satisfies $D_{i'j'} \ge 3d/2 > d + \sqrt{d}$, while $e \notin \mathcal X$ has $\dist_{\mathcal E}(i, j) = 1$.
Since $v_0$ is ordinary with at most $B_0$ leaves, its largest ancestor subtree with at most $B_0$ leaves contains $\mathcal S_-$ or $\mathcal S_+$, and hence an endpoint of $e$.
By Lemma~\ref{lem:paths}, each of its at most $B_0$ leaves meets at most two edges of $\mathcal E$, so at most $2B_0$ vertices $v$ charge $v_0$, adding at most $2 B_0 C_L m_0$ pairs to $\mathcal X$; enlarging $C_L$ finishes the proof.
\end{proof}

\subsection{Proof of the lower bound}\label{sec:dual}

Assume $H_i=0$ for all $i$. Set $\lambda_i = B_*(Q_i)$ and $I_* = I_{\lambda_*}(d)$.
By \eqref{eq:geo-spacing}, for large $k$ we have
\[
\lambda_i = 1 + a|Q_i|^{-\beta} = 1 + O(r^{-\beta})
\quad \text{and} \quad
D(Q) \ge d(1 - C k^{-2}) \ge D_*.
\]
Since $d r^{-\beta} = o(1)$, by \eqref{eq:I} we have $I_{\lambda_i}(d) = (1 + o(1))I_*$ uniformly in $i$, with $I_* \ge c d^{-\nu} e^{-d}$.

\begin{proposition}\label{prop:dual}
Uniformly over all configurations in $\overline{\mathcal Y}_k$ with $H_i = 0$ for $1 \le i \le k$,
\begin{equation}\label{eq:dual}
F_{B_*}(Q) \ge C_k + c r^{-\beta}\sum_{i = 1}^k t_i^2 - o(1).
\end{equation}
\end{proposition}

\begin{proof}
\emph{Step 1. Truncation and removal of exceptional pairs.}
Order and orient the $m_0 + 4$ paths of Lemma~\ref{lem:paths}, enumerate the $k$ sites along each path in turn, and let $\Sigma_i$ be the sites strictly preceding $i$.
Since $\min_i |Q_i|\asymp r$, telescoping from $F_{B_*}(\varnothing) = 0$ and summing \eqref{eq:freeze} with error $O(k r^{-1 - \beta}) = o(1)$, we obtain
\[
F_{B_*}(Q) = \sum_{i = 1}^k \Delta_i F_{\lambda_i}(\Sigma_i) + o(1).
\]
Let $P_i^-$ consist of the last $J_0$ predecessors of $i$ on its oriented path, or all such predecessors if fewer than $J_0$, and set $A_i = \{j \in \Sigma_i \setminus P_i^- : D_{ij} \le Ld\}$.
Since $2L \le J_0$, by Lemma~\ref{lem:exception} every $j \in A_i$ satisfies $\{i, j\} \in \mathcal X$, and by volume comparison we have $|A_i| \le (4L + 1)^n =: N_L$.
Dropping $\Sigma_i \setminus (P_i^- \cup A_i)$, by Lemma~\ref{lem:mix} we incur a total error of $O(k e^{-3Ld/4}) = o(1)$.
Whenever $A_i \ne \varnothing$, which occurs for at most $|\mathcal X| \le C_L(m_0 + 1)$ sites, we subtract Lemma~\ref{lem:finite} with $N = J_0 + N_L + 1$ for $P_i^- \cup A_i$ and $P_i^-$ to obtain
\[
\Delta_i F_{\lambda_i}(P_i^- \cup A_i) - \Delta_i F_{\lambda_i}(P_i^-)
= -\sum_{j \in A_i} I_{\lambda_i}(D_{ij}) + O\bigl(e^{-(1 + \eta_0)d}\bigr).
\]
Each pair in $\mathcal X$ enters at most one set $A_i$.
By Lemma~\ref{lem:exception} and \eqref{eq:I}, the at most $C_L$ pairs violating $D_{ij} > d + \sqrt{d}$ contribute $O_L(I_*) = o(1)$, while all others satisfy $I_{\lambda_i}(D_{ij}) \le C I_* e^{-\sqrt{d}} = o(I_*)$, so removing all $A_i$ costs $o(1) + o(I_*)m_0$.

Define $G_i = I_{\lambda_i}(d) - I_{\lambda_i}(D_{e_i})$ if $i$ has an immediate predecessor along $e_i \in \mathcal E$, and $G_i = I_{\lambda_i}(d)$ if $i$ starts a path.
When $e_i$ exists, $D_{e_i} \in [d(1 - C k^{-2}),\, d + \sqrt{d}]$ and $\delta_{e_i} \le 1$, so by \eqref{eq:I} we have
\begin{align*}
G_i &\ge c I_*(D_{e_i} - d) \ge c I_*\delta_{e_i} - c I_* k^{-2}, && d \le D_{e_i} \le d + 1, \\
G_i &\ge I_{\lambda_i}(d) - I_{\lambda_i}(d + 1) \ge c I_* \ge c I_*\delta_{e_i}, && D_{e_i} > d + 1, \\
|G_i| &\le C I_* d k^{-2}, && D_{e_i} < d.
\end{align*}
Hence $G_i \ge c I_*\delta_{e_i} - C I_* d k^{-2}$ in all cases; summing over the $m_0 + 4$ path starts and all $e \in \mathcal E$, with $k I_* d k^{-2} = o(1)$, we obtain
\begin{equation}\label{eq:cost}
\sum_{i = 1}^k G_i \ge c I_*\biggl(m_0 + 4 + \sum_{e \in \mathcal E} \delta_e\biggr) - o(1).
\end{equation}

\smallskip\noindent\emph{Step 2. Straightening along paths.}
Suppose first that $|P_i^-| = J_0$.
Translate $Q_i$ to $0$, rotate the first backward bond onto the positive $e_1$-axis, write $x = (x_1, \dots, x_{J_0})$ for $P_i^-$ in backward order, and set $\bar x = (\bar x_1, \dots, \bar x_{J_0})$ with $\bar x_j = j d e_1$ and $x_0 = \bar x_0 = 0$.
Define
\[
\Phi_\lambda(x) = F_\lambda(\{0, x_1, \dots, x_{J_0}\}) - F_\lambda(\{x_1, \dots, x_{J_0}\}) - M(\lambda) + I_\lambda(|x_1|),
\]
so
\[
\Phi_\lambda(\bar x) = h_\lambda(d) - M(\lambda) + I_\lambda(d)
\quad \text{and} \quad
|x_1| = D_{e_i}.
\]
Let $\Theta_i$ be the sum of $\delta_e$ over these $J_0$ backward edges.
By Lemma~\ref{lem:bend}, $x_j - \bar x_j = d\ell_j e_1 + d z_j$ with $z_j \perp e_1$ and $\max_j(|\ell_j| + |z_j|^2) \le C\Theta_i = o(1)$.
Along $x(t) = (1 - t)\bar x + t x$ for $0 \le t \le 1$, pairs stay at distance at least $(1 - o(1))d \ge D_0$ with $|x_j(t)| \ge 2(1 - o(1))d$ for $j \ge 2$, so by \eqref{eq:I} and Lemma~\ref{lem:finite} we have
\[
\sum_{j = 0}^2 |D_x^j \Phi_{\lambda_i}(x(t))| \le C e^{-(1 + \eta_0/2)d}.
\]
Because the reflection $(y_1, y') \mapsto (y_1, -y')$ preserves $\Phi_{\lambda_i}$ and fixes $0$ and $\bar x$, all transverse first derivatives of $\Phi_{\lambda_i}$ vanish at $\bar x$, including when $n = 2$.
Expanding to second order along $x(t)$, we obtain
\begin{align*}
|\Phi_{\lambda_i}(x) - \Phi_{\lambda_i}(\bar x)| &\le C d^2 e^{-(1 + \eta_0/2)d}\Theta_i, \\
\Delta_i F_{\lambda_i}(P_i^-) &\ge h_{\lambda_i}(d) + G_i - C d^2 e^{-(1 + \eta_0/2)d}\Theta_i.
\end{align*}
Each edge belongs to at most $J_0$ full segments. Since $d^2 e^{-(1+\eta_0/2)d}=o(I_*)$, the total error over these segments is $o(I_*)\sum_{e\in\mathcal E}\delta_e$.

For each of the at most $J_0(m_0 + 4)$ sites with $|P_i^-| < J_0$, every $j \in P_i^-$ at least two steps back satisfies $D_{ij} \ge (2 - o(1))d > 3d/2$ by Lemma~\ref{lem:bend}, so by \eqref{eq:chain} and Lemma~\ref{lem:finite} we get
\[
\Delta_i F_{\lambda_i}(P_i^-) \ge h_{\lambda_i}(d) + G_i - C\bigl(e^{-(1 + \eta_0)d} + e^{-3d/2}\bigr).
\]
This bound holds also when $P_i^- = \varnothing$, since $\Delta_i F_{\lambda_i}(\varnothing) = M(\lambda_i)$ and $G_i = I_{\lambda_i}(d)$.
Since $e^{-(1 + \eta_0)d} + e^{-3d/2} = o(I_*)$, these sites contribute $o(1) + o(I_*)m_0$; absorbing all $o(I_*)$ errors into \eqref{eq:cost}, we deduce
\[
F_{B_*}(Q) \ge \sum_{i = 1}^k h_{\lambda_i}(d) - o(1).
\]

\smallskip\noindent\emph{Step 3. Radial gain.}
By \eqref{eq:geo-gain} and the smoothness of $p(t)^{-\beta}$ near $t = 0$, we have
\[
\sum_{i = 1}^k (\lambda_i - \lambda_*) \ge c r^{-\beta}\sum_{i = 1}^k t_i^2 - C k^{-1} r^{-\beta},
\qquad
|\lambda_i - \lambda_*| \le C r^{-\beta}|t_i|.
\]
Expanding $h_{\lambda_i}(d)$ around $\lambda_*$ via \eqref{eq:derh} and $\partial_\lambda h_{\lambda_*}(d) \to M'(1) > 0$, we obtain
\[
\sum_{i = 1}^k \bigl(h_{\lambda_i}(d) - h_{\lambda_*}(d)\bigr)
\ge c r^{-\beta}\sum_{i = 1}^k t_i^2 - C r^{-2\beta}\sum_{i = 1}^k t_i^2 - C k^{-1} r^{-\beta}.
\]
Since $r^{-\beta} \to 0$, $k^{-1} r^{-\beta} = o(1)$, and $k h_{\lambda_*}(d) = C_k$, this proves \eqref{eq:dual}.
\end{proof}

\section{Proof of Theorem~\texorpdfstring{\ref{th:main}}{1.1}}\label{sec:intersection}

We now lift the configuration estimates of Sections~\ref{sec:scale} and~\ref{sec:spherical-geometry} to $H$, establishing uniform coercivity on the orthogonality-constrained slices, persistence of the mod-two intersection, and Palais--Smale splitting.
We complete the proof for $0<\beta<1$ in Section~\ref{sec:end} and for $\beta\ge1$ in Section~\ref{sec:fast}.

Set $Z_0 = \chi W^{q - 1} \in C_c^\infty(\R^n)$, and for any finite set $Q = \{Q_1, \dots, Q_{|Q|}\} \subset \R^n$, write $Z_{i,j}^Q = Z_j(\cdot - Q_i)$ for $1 \le i \le |Q|$ and $0 \le j \le n$.
Denote the inner product on $H$ by $(u, v)_H = \int (\nabla u \cdot \nabla v + u v)\dd x$.

\subsection{Local coercivity}

\begin{lemma}\label{lem:coercive}
After enlarging $r_0$ once uniformly while keeping $J_1''(W)[Y, Y] < 0$, let $V_0, B \in L^\infty(\R^n)$ satisfy $\essinf_{\R^n} V_0 > 0$, $1 \le B \le 1 + \varepsilon_0$, and $V_0(x), B(x) \to 1$ as $|x| \to \infty$.
There exist $\gamma, D_1, R_1 > 0$, depending on $V_0$ and $B$ but independent of $|Q|$, such that whenever $Q \subset \R^n$ is finite with $D(Q) \ge D_1$ and $\min_i |Q_i| \ge R_1$, and $w \in H$ satisfies $\int Z_{i,j}^Q w \dd x = 0$ for $1 \le i \le |Q|$ and $0 \le j \le n$,
\[
J_{V_0}''(U_{B, Q})[w, w] \ge 4\gamma \|w\|_H^2.
\]
\end{lemma}

\begin{proof}
\emph{Step 1. Single-center spectral gap.}
Write $\mathcal Q = J_1''(W)$.
If no uniform gap exists, take $r_0 \to \infty$ and unit vectors $w_j \in H$ with $\int Z_l w_j \dd x = 0$ for $0 \le l \le n$ and $\mathcal Q[w_j, w_j] \le o(1)$, and pass to a weak limit $w_j \rightharpoonup w$ in $H$.
Then $w_j \to w$ in $L^2_{\mathrm{loc}}(\R^n)$; since $Z_0 \to W^{q - 1}$, $Z_i \to \partial_i W$ in $L^2(\R^n)$, and $W(x) \to 0$ at infinity, we obtain
\[
\begin{gathered}
\int W^{q - 2} w_j^2 \dd x \to \int W^{q - 2} w^2 \dd x,
\qquad
(w, W)_H = \int w W^{q - 1}\dd x = 0, \\
\int w\,\partial_i W \dd x = 0 \quad \text{for } 1 \le i \le n,
\qquad
\mathcal Q[w, w] + 1 - \|w\|_H^2 \le 0.
\end{gathered}
\]
By \eqref{eq:ground} and the spectral nondegeneracy of the ground state \cite{Frank, Kwong}, $W$ has Morse index $1$ with $\mathcal Q[W, W] < 0$ and $\ker\mathcal Q = \operatorname{span}\{\partial_1 W, \dots, \partial_n W\}$, so $\mathcal Q \ge 0$ on $W^{\perp_H}$.
With $\|w\|_H \le 1$, we must have $\|w\|_H = 1$ and $\mathcal Q[w, w] = 0$, hence $\mathcal Q[w, v] = 0$ for all $v \in W^{\perp_H}$.
Since also $\mathcal Q[w, W] = (2 - q)(w, W)_H = 0$, we obtain $w \in \ker\mathcal Q$.
From $\int w\,\partial_i W \dd x = 0$, we conclude that $w = 0$, contradicting $\|w\|_H = 1$.
Fixing $r_0$ large, we obtain $c_W > 0$ such that
\begin{equation}\label{eq:singlegap}
J_1''(W)[w, w] \ge c_W \|w\|_H^2
\end{equation}
whenever $\int Z_l w \dd x = 0$ for $0 \le l \le n$.

\smallskip\noindent\emph{Step 2. Localization across all centers.}
Fix $r_1 > 2r_0$ and a smooth radial cutoff $\phi_* \in [0, \pi/2]$ equal to $\pi/2$ on $B_1(0)$ and $0$ outside $B_2(0)$.
For $D(Q) \ge D_1 > 4r_1$, set $\phi_i(x) = \sin\phi_*((x - Q_i)/r_1)$ for $1 \le i \le |Q|$, and define $\phi_0(x) = \cos\phi_*((x - Q_i)/r_1)$ on each $B_{2r_1}(Q_i)$ and $\phi_0 = 1$ elsewhere, so $\sum_{i = 0}^{|Q|} \phi_i^2 = 1$ and $\sum_{i = 0}^{|Q|} |\nabla\phi_i|^2 \le C r_1^{-2}$.
Applying Lemma~\ref{lem:uniform} to $\{Q_i\}$ and removing the remaining sites via \eqref{eq:single} and \eqref{eq:packing}, we obtain, as $\min\{D(Q), \min_i |Q_i|\} \to \infty$,
\begin{equation}\label{eq:nearpeak}
\|U_{B, Q} - W_{Q_i}\|_{L^\infty(B_{2r_1}(Q_i))}
\le C\|e^{\mu|\cdot - Q_i|}(B - 1)W_{Q_i}\|_\infty + C_{r_1} e^{-(\mu/2)D(Q)} \longrightarrow 0
\end{equation}
uniformly in $i$, and similarly on $B_R(Q_i)$ for any fixed $R > 0$ with $C_R$ in place of $C_{r_1}$.

Since $\phi_i = 1$ on $B_{r_1}(Q_i) \supset \supp Z_{i,j}^Q$, each $\phi_i w$ satisfies the orthogonality constraints at $Q_i$.
On $B_{2r_1}(Q_i)$, we have $V_0 \to 1$ and $U_{B, Q}^{q - 2} \to W_{Q_i}^{q - 2}$ in $L^\infty$ by \eqref{eq:nearpeak}, while on $\supp\phi_0$ we have $|U_{B, Q}| \le C e^{-c r_1}$ and $\essinf_{\R^n} V_0 > 0$.
Thus, for $r_1, D_1, R_1$ large, by \eqref{eq:singlegap} we have
\[
J_{V_0}''(U_{B, Q})[\phi_i w, \phi_i w] \ge \frac{c_W}{2}\|\phi_i w\|_H^2,
\qquad
J_{V_0}''(U_{B, Q})[\phi_0 w, \phi_0 w] \ge c\|\phi_0 w\|_H^2
\]
for $1 \le i \le |Q|$.
By the IMS localization identity \cite{Frank}, we deduce
\begin{align*}
J_{V_0}''(U_{B, Q})[w, w]
&= \sum_{i = 0}^{|Q|} J_{V_0}''(U_{B, Q})[\phi_i w, \phi_i w] - \int w^2 \sum_{i = 0}^{|Q|} |\nabla\phi_i|^2 \dd x \\
&\ge c\sum_{i = 0}^{|Q|} \|\phi_i w\|_H^2 - C r_1^{-2}\|w\|_2^2 \ge 4\gamma\|w\|_H^2
\end{align*}
after fixing $r_1$ large and then taking $D_1$ and $R_1$ large.
\end{proof}

Returning to the family $\overline{\mathcal Y}_k$ of Section~\ref{sec:spherical-geometry}, we again assume $k_2\to\infty$ and $k_2=o(k)$.
Write $Q=Q(y)$ and $U_Q=U_{B_*,Q}$ whenever $D(Q)>D_0$.

\begin{lemma}\label{lem:wall}
There exist $c, \gamma, \rho_0 > 0$ independent of $k$ such that for large $k$, if $y \in \overline{\mathcal Y}_k$ and $w \in H$ satisfy $H_i(y) = 0$, $\int Z_{i,j}^Q w \dd x = 0$ for $1 \le i \le k$ and $0 \le j \le n$, and $\|w\|_H \le \rho_0$, then
\begin{equation}\label{eq:wall}
J(U_Q + w) \ge C_k + c r^{-\beta}\sum_{i = 1}^k t_i^2 + \gamma\|w\|_H^2 - o(1).
\end{equation}
\end{lemma}

\begin{proof}
Since $D(Q) \to \infty$ by \eqref{eq:geo-spacing} and $\min_i |Q_i| \asymp r \to \infty$, by Lemma~\ref{lem:coercive} with $V_0 = V$ and $B = B_*$, we have
\[
J''(U_Q)[w, w] \ge 4\gamma\|w\|_H^2.
\]
For $\varphi_q(s) = s^q$, extended by zero for $s \le 0$, by Taylor's theorem we have
\[
\biggl|\varphi_q(s + t) - \varphi_q(s) - \varphi_q'(s)t - \frac{1}{2}\varphi_q''(s)t^2\biggr|
\le C\bigl(|t|^q + \mathbf{1}_{\{q > 3\}} |s|^{q - 3}|t|^3\bigr).
\]
Since $\|U_Q\|_\infty \le C$, by Sobolev embedding the integrated remainder is at most $C(\|w\|_H^{\min\{q, 3\}} + \|w\|_H^q)$.
By $J_{B_*}'(U_Q)[w] = 0$, \eqref{eq:physical} at $b = 0$, and Proposition~\ref{prop:dual}, for small $\rho_0 \in (0, 1]$ we get \eqref{eq:wall}.
\end{proof}

\begin{remark}\label{rem:params}
The fixed constants are chosen without circularity: first $\eta_0$ in Lemma~\ref{lem:finite}, $r_0$ in Lemmas~\ref{lem:coercive} and~\ref{lem:chord}, $\varepsilon_0, D_0$ in Section~\ref{sec:kkt} and Lemma~\ref{lem:chord}, and $b_0, D_*$ in Lemma~\ref{lem:chord}; next $L, J_0, \xi, \varepsilon_*$ in Section~\ref{sec:scale}, $\alpha_1, \alpha_2, \sigma, B_0$ in Section~\ref{sec:spherical-geometry}, and $r_1, \gamma, D_1, R_1, \rho_0$ for $(V, B_*)$ and $(V_-, 1)$ in Section~\ref{sec:fast}, lowering $b_0, \rho_0$ once in Lemma~\ref{lem:intersect}, and finally $k$ large.
\end{remark}

\subsection{Intersection and compactness}

Take any sequence $k = k_1 + k_2$ as in Section~\ref{sec:spherical-geometry} satisfying
\begin{equation}\label{eq:ratio}
\liminf_{k \to \infty} k_2 r^{-\beta} > 0.
\end{equation}
For $h : \mathcal A_k \to H$ and $(x, y)$ with $D(Q(y)) > D_0$, impose
\begin{equation}\label{eq:test}
H_i(y) = 0,
\qquad
\int Z_{i,j}^Q\bigl(h(x) - U_Q\bigr)\dd z = 0
\end{equation}
for $1 \le i \le k$ and $0 \le j \le n$ in any local labeling, restricting to $\|h(x) - U_Q\|_H < \rho_0$.
Let $\mathcal D_k$ be the set of maps $h_1$ from jointly continuous homotopies $h_t : \mathcal A_k \to H$ with $h_0 = f$, $h_t = f$ on $\partial\mathcal A_k$, and $J(h_{t_2}) \le J(h_{t_1})$ for $0 \le t_1 \le t_2 \le 1$.

\begin{lemma}\label{lem:intersect}
After decreasing $b_0$ and $\rho_0$ once independently of $k$, for all sufficiently large $k$ and every $h \in \mathcal D_k$, there exists $(x, y) \in \Int\mathcal A_k \times \mathcal Y_k$ with $D(Q(y)) > D_0$ and $\|h(x) - U_{Q(y)}\|_H < \rho_0$ solving \eqref{eq:test}.
\end{lemma}

\begin{proof}
\emph{Step 1. Uniqueness and transversality at $h = f$.}
Take $\rho_0 \le \|W\|_{L^2(B_1(0))}/4$, and let $(P, b) \in \mathcal A_k$ and $y \in \overline{\mathcal Y}_k$ solve \eqref{eq:test} for $f_0 = U_P + \sum_{j = 1}^k b_j Y_j$ with $U_P = U_{B_*, P}$ and $\|f_0 - U_Q\|_H < \rho_0$.
If $\min_j |Q_i - P_j| > R$ for a fixed $R > 2r_0 + 1$, then by \eqref{eq:nearpeak}, \eqref{eq:tail}, \eqref{eq:unif}, and \eqref{eq:packing} we have
\[
\|W\|_{L^2(B_1(0))}/2 \le \|f_0\|_{L^2(B_1(Q_i))} \le C e^{-c R},
\]
impossible for large $R$.
Since $D(Q) \to \infty$, after relabeling we have $|Q_i - P_i| \le R$ for all $i$ and $D(P) \to \infty$.
For $1 \le i \le k$, $1 \le j \le n$, and $z \in \R^n$, set $\Phi_i = (\Phi_{i,1}, \dots, \Phi_{i,n})$ and
\[
\Phi_{i,j}(P, b, z) = \int Z_j(x - z) f(P, b)(x)\dd x,
\qquad
\kappa_0 = \int \chi|\partial_1 W|^2 \dd x > 0.
\]
By \eqref{eq:kkt}, \eqref{eq:test}, and the parity of $Z_j Y$, we have $\Phi_i(P, b, Q_i) = 0$, while $\Phi_i(P, b, P_i) = 0$ identically.
For $|z - P_i| \le \delta$ and large $k$, integrating by parts and applying \eqref{eq:nearpeak}, we compute
\[
\begin{aligned}
\partial_{z_l}\Phi_{i,j}(P, b, z) 
&= -\int (\partial_l Z_j)(x) W(x)\dd x + O(\delta + b_0) + o(1) \\
&= \kappa_0 \delta_{jl} + O(\delta + b_0) + o(1).
\end{aligned}
\]
Fixing $\delta > 0$ small and lowering $b_0$ so the error has operator norm at most $\kappa_0/2$, we obtain $|\Phi_i(P, b, z)| \ge (\kappa_0/2)|z - P_i|$ on $|z - P_i| \le \delta$.
Set $R' = R + 2r_0 + 2$.
By strict radial decrease of $W$, and since only $Y_i$ meets $B_{R'}(P_i)$, we have
\[
\eta := \min_{\delta \le |v| \le R} \|W(\cdot - v) - W\|_{L^2(B_{R'}(0))} > 0,
\qquad
\|f_0 - U_P\|_{L^2(B_{R'}(P_i))} = |b_i|\|Y\|_2 \le C b_0.
\]
If $\delta \le |Q_i - P_i| \le R$, we would get $\eta \le \rho_0 + C b_0 + o(1)$, contradicting $\rho_0 + C b_0 < \eta/2$.
Hence $|Q_i - P_i| < \delta$, so $Q_i = P_i$ for all $i$, and the $j = 0$ equations read $b_i \int \chi^2 W^q \dd x = 0$, whence $b_i = 0$.

Put $M_k = (k - 1) + k(n + 1) = k(n + 2) - 1$.
By Section~\ref{sec:gains}, we have
\[
\dim\Int\mathcal A_k + \dim\mathcal Y_k = M_k,
\]
and at $h = f$ the map in \eqref{eq:test} is $C^1$ by Lemma~\ref{lem:uniform}.
Writing primes for tangent vectors at $P = Q$, $b = 0$, and $H_i = 0$, and differentiating $\Phi_i(P, b, P_i) \equiv 0$, we obtain
\[
D\Phi_i[P', b', Q_i'] = D_z\Phi_i(P, 0, P_i)[Q_i' - P_i'] = \bigl(\kappa_0 I_n + o(1)\bigr)(Q_i' - P_i').
\]
Setting this to zero, we get $Q_i' = P_i'$, and differentiating the $j = 0$ equations, we obtain $b_i' = 0$.
By Lemma~\ref{lem:coincidence}, the initial solution $(x_0,y_0)$ is unique, strictly interior, and transverse. Put $p_*=(0,x_0,y_0)$.

\smallskip\noindent\emph{Step 2. Compactness of the zero set.}
Reparametrizing an admissible homotopy $h_t$, assume $h_t = f$ on $[0, 1/4]$ and $h_t = h_1$ on $[3/4, 1]$.
Set
\[
\Omega = \bigl\{(t, x, y) \in [0, 1] \times \Int\mathcal A_k \times \mathcal Y_k : D(Q(y)) > D_0,\ \|h_t(x) - U_Q\|_H < \rho_0\bigr\},
\]
a smooth $(M_k + 1)$-manifold with boundary $\Omega \cap \{t = 0, 1\}$.
Since $U_Q$ is relabeling-invariant, \eqref{eq:test} defines a continuous section $S$ of the rank-$M_k$ smooth bundle $E_k \to \Omega$ pulled back from the zero-sum subbundle and $n + 1$ copies of the permutation bundle over $\mathcal Y_k$.
At any limit point of zeros in $[0,1]\times\mathcal A_k\times\overline{\mathcal Y}_k$, we have $H_i=0$ for all $i$, so $D(Q)>D_0$ and the width and tilt bounds are strict by Lemma~\ref{lem:geo-basic}.
By continuity, \eqref{eq:test} holds and $\|h_t(x)-U_Q\|_H\le\rho_0$.
By Proposition~\ref{prop:trial}, monotonicity of $J$, and Lemma~\ref{lem:wall} we obtain
\[
c r^{-\beta}\sum_{i = 1}^k t_i^2 + \gamma\|h_t(x) - U_Q\|_H^2 \le J(f(x)) - C_k + o(1) \le o(1).
\]
For large $k$, this rules out $x \in \partial\mathcal A_k$, $\|h_t(x) - U_Q\|_H = \rho_0$, and $\max_i |t_i| = \sigma$ by \eqref{eq:geo-boundary} and \eqref{eq:ratio}, so $\mathcal Z = S^{-1}(0)$ is compact in $\Omega$.

\smallskip\noindent\emph{Step 3. Mod-two cobordism.}
Suppose $\mathcal Z \cap \{t = 1\} = \varnothing$, and pick a relatively open set $\mathcal O \supset \mathcal Z$ with compact $\overline{\mathcal O} \subset \Omega \cap \{t < 1\}$.
In a small spatial chart $z$ centered at $(x_0, y_0)$ and a $t$-independent frame of $E_k$ in $\mathcal O \cap \{t < 1/4\}$, we have
\[
S(t, z) = M_0 z + \varrho(z)
\]
with $M_0 = D_z S(0, 0)$ invertible and $|\varrho(z)| \le |M_0 z|/2$.
Cutting off $\varrho$ to $0$ on a smaller neighborhood $\mathcal O_1$ of $p_*$ and $1$ outside the chart, we obtain $S_1$ with $S_1^{-1}(0) = \mathcal Z$ and $S_1(t, z) = M_0 z$ on $\mathcal O_1$.
Pick a relatively open neighborhood $\mathcal O_0$ of $p_*$ with $\overline{\mathcal O_0} \subset \mathcal O_1$, and set
\[
K_0 = (\overline{\mathcal O} \setminus \mathcal O) \cup \bigl((\overline{\mathcal O} \setminus \mathcal O_0) \cap \{t = 0\}\bigr).
\]
Mollifying $S_1$ in finitely many charts outside $\overline{\mathcal O_0}$ via a smooth partition of unity, we build a smooth section $\widetilde S$ equal to $M_0 z$ on $\overline{\mathcal O_0}$ and nonzero on $K_0$, so $K_1 = (\overline{\mathcal O} \setminus \mathcal O_0) \cap \widetilde S^{-1}(0)$ is compact in $\mathcal O \cap \{t > 0\}$.

Choose smooth sections $g_1, \dots, g_{N_0}$ supported in $\mathcal O \cap \{t > 0\}$ spanning $E_k$ over a neighborhood $\mathcal U \subset \mathcal O \cap \{t > 0\}$ of $K_1$.
For small $v \in \R^{N_0}$, $\widetilde S + \sum_{j = 1}^{N_0} v_j g_j$ agrees with $\widetilde S$ near $K_0 \cup (\overline{\mathcal O} \cap \{t = 0\})$, stays transverse to $0$ on $\overline{\mathcal O_0}$, and stays nonzero on $(\overline{\mathcal O} \setminus \mathcal O_0) \setminus \mathcal U$.
By parametric transversality and the Morse--Sard theorem \cite{Hirsch}, for a generic small $v$ we obtain a smooth section $\widehat S$ agreeing with $\widetilde S$ near $K_0 \cup (\overline{\mathcal O} \cap \{t = 0\})$ and transverse to $0$ on $\mathcal O$.
Its zero set $\widehat S^{-1}(0) \cap \mathcal O$ is a compact smooth $1$-manifold with single boundary point $p_*$, contradicting the classification of compact $1$-manifolds \cite{Milnor}.
The same argument applies to any continuous section of a rank-$M$ bundle over a smooth $(M + 1)$-manifold with boundary $\{t = 0, 1\}$ and compact zero set that is $t$-independent and $C^1$ near $t = 0$ with a unique transverse zero at $t = 0$.
\end{proof}

Next we record the Palais--Smale splitting for general $V$, used in both cases below.

\begin{lemma}\label{lem:ps}
Let $V \in L^\infty(\R^n)$ satisfy $\essinf_{\R^n} V > 0$ and $V(x) \to 1$ as $|x| \to \infty$, and let $(u_j)$ be a sequence in $H$ satisfying
\[
J(u_j) \to \bar c,
\qquad
J'(u_j) \to 0 \quad \text{in } H^*.
\]
Then along a subsequence $u_j \rightharpoonup u$ in $H$ for a critical point $u$ of $J$ with either $u \equiv 0$ or $u > 0$ on $\R^n$, and for some integer $l \ge 0$,
\begin{equation}\label{eq:quantum}
\bar c = J(u) + l m. 
\end{equation}
\end{lemma}

\begin{proof}
The sequence $(u_j)$ is bounded in $H$, since
\[
J(u_j) - \frac{1}{q}J'(u_j)[u_j] = \bigl(\frac{1}{2} - \frac{1}{q}\bigr)\int (|\nabla u_j|^2 + V u_j^2)\dd x.
\]
Along a subsequence, $u_j \rightharpoonup u$ in $H$, $u_j \to u$ in $L^2_{\mathrm{loc}}(\R^n) \cap L^q_{\mathrm{loc}}(\R^n)$, so $J'(u) = 0$; testing with $u_- = \max\{-u, 0\}$, we get $u \ge 0$.
By the Br\'ezis--Kato lemma \cite{Struwe}, elliptic regularity, and the Harnack inequality \cite{GT}, either $u \equiv 0$ or $u > 0$ on $\R^n$, and the same holds when $V \equiv 1$.

Set $v_j = u_j - u$.
Since $V(x) \to 1$ at infinity and $v_j \to 0$ in $L^2_{\mathrm{loc}}(\R^n)$, we have $\|(V - 1)v_j\|_2 \to 0$, and by the Br\'ezis--Lieb lemma and local $L^q$ convergence \cite{Struwe, Willem} we obtain
\[
J_1'(v_j) \to 0 \quad \text{in } H^*,
\qquad
J(u_j) = J(u) + J_1(v_j) + o(1).
\]
By Lions' vanishing lemma \cite{Lions, Willem}, either $v_j \to 0$ in $H$ or, along a subsequence, there exist $y_j$ with $|y_j| \to \infty$ such that $v_j(\cdot + y_j)$ converges weakly to a nonzero, hence positive, critical point of $J_1$.
By uniqueness of the positive ground state \cite{Frank, Kwong}, shifting $y_j$, we have $v_j(\cdot + y_j) \rightharpoonup W$.
For $\tilde v_j = v_j - W_{y_j}$, we have $\|\tilde v_j\|_H^2 = \|v_j\|_H^2 - \|W\|_H^2 + o(1)$, $J_1(\tilde v_j) = J_1(v_j) - m + o(1)$, and $J_1'(\tilde v_j) \to 0$ in $H^*$.
By $H$-boundedness of $(u_j)$, iterating this splitting \cite{BLi, BLions, Struwe, Willem} ends after finitely many steps $l \ge 0$, proving \eqref{eq:quantum}.
\end{proof}

\subsection{The case \texorpdfstring{$0<\beta<1$}{0 < beta < 1}}\label{sec:end}

\begin{proof}[Proof of Theorem~\ref{th:main} for $0<\beta<1$]
For large $k$ satisfying \eqref{eq:ratio}, by Proposition~\ref{prop:trial}, Lemma~\ref{lem:intersect}, and Lemma~\ref{lem:wall}, the minimax value satisfies
\begin{equation}\label{eq:pslevel}
\begin{gathered}
c_k = \inf_{h \in \mathcal D_k} \max_{x \in \mathcal A_k} J(h(x)), \\
\max_{\partial\mathcal A_k} J(f) \le C_k - c,
\qquad
c_k = C_k + o(1) = km + b(k) + o(1).
\end{gathered}
\end{equation}
If $c_k$ were not a Palais--Smale level of $J$, there would exist $\delta \in (0, c/4)$ and $\eta > 0$ such that
\[
\max_{\partial\mathcal A_k} J(f) < c_k - 2\delta,
\qquad
\|\nabla J(u)\|_H \ge \eta
\]
whenever $|J(u) - c_k| \le 2\delta$.
Using a standard normalized negative gradient vector field cut off outside $\{|J - c_k| < 2\delta\}$ \cite{Struwe, Willem}, which fixes $f(\partial\mathcal A_k)$ and decreases $J$ monotonically, we deform any $h \in \mathcal D_k$ with $\max_{\mathcal A_k} J(h) < c_k + \delta/2$ into a map in $\mathcal D_k$ below $c_k - \delta$, a contradiction.
Thus each $c_k$ is a Palais--Smale level of $J$.

For large integers $\ell$, set $k_1 = 2^\ell$ and $j_\ell = 2^{\lfloor \beta\log_2(k_1\log k_1) \rfloor}$, passing to a subsequence of $\ell$ such that
\[
b(k_1) \bmod m \longrightarrow b_\infty \in \R/m\Z,
\qquad
\frac{j_\ell}{(k_1\log k_1)^\beta} \longrightarrow \gamma_\infty \in \biggl[\frac{1}{2}, 1\biggr].
\]
Fix any integer $p \ge 0$ and take $k_2 = 2^{-p} j_\ell$ and $k = k_1 + k_2$.
For large $\ell$, $k_2$ is a power of two satisfying $k_2 \to \infty$, $k_2 = o(k)$, $k_2 r^{-\beta} \asymp 2^{-p}$, and $k_2 \le (k_1\log k_1)^\beta$.
By \eqref{eq:step} with $A_0 = 1$ and \eqref{eq:pslevel}, along this subsequence we obtain
\begin{equation}\label{eq:residue}
c_{k_1 + 2^{-p} j_\ell} \bmod m \longrightarrow b_\infty + (1 - \beta)c_V \biggl(\frac{2\pi}{\beta}\biggr)^\beta \gamma_\infty\, 2^{-p} \quad \text{in } \R/m\Z.
\end{equation}
For large $p$, the second term on the right-hand side of \eqref{eq:residue} lies in $(0, m/2)$ and takes pairwise distinct values.
If \eqref{eq:problem} had only finitely many solution energies, Lemma~\ref{lem:ps} would confine every $c_{k_1 + 2^{-p} j_\ell} \bmod m$ to a single finite subset of $\R/m\Z$, contradicting \eqref{eq:residue} as in \cite{DS}.
\end{proof}

\subsection{The case \texorpdfstring{$\beta\ge1$}{beta >= 1}}\label{sec:fast}

We now assume $\beta \ge 1$.
By \eqref{eq:power}, with $a_0 = a/2$ we have $a_0 |x|^{-\beta} \le V(x) - 1 \le 2a |x|^{-\beta}$ for $|x| > r_V$ when $r_V$ is large.
Take $B \equiv 1$, $k = 2^\ell$ with $\ell \ge 2$, and $b_0 > 0$ from Lemma~\ref{lem:chord}.
Define $\mathcal M_k$ as in Definition~\ref{def:trial}, replacing the condition $2\pi\rho/k\in\mathcal I_k$ by
\[
\frac{k\log k}{8\pi}\le\rho\le T_0:=k^{3\beta+2}.
\]
In this subsection put $f(P,b)=U_{1,P}+\sum_{i=1}^k b_iY_i$.

For the dual family, take the equatorial quotient $\mathcal K_k$ of Lemma~\ref{lem:coincidence} with $k_1 = k_2 = k/2$, of dimension $(k - 2)(n - 2)$.
Attach weights $\xi_1, \dots, \xi_k > 0$ summing to $1$, permuted jointly with the leaves, set $Q_i = (k^2/\xi_i)\omega_i$, and write $\mathcal Y_k^{\mathrm{f}}$ for this open simplex bundle over $\mathcal K_k$ and $U_Q = U_{1, Q}$.
By \eqref{eq:geo-separated}, $|\omega_i - \omega_j| \ge 2\sin(\Lambda/k) \ge c/k$ for $i \ne j$, so $D(Q) \ge c k$, while $k^2 \le \min_i |Q_i| \le k^3$ since $\max_i \xi_i \ge 1/k$.

With the constants $c, C$ of Lemma~\ref{lem:compare} for $B \equiv 1$, define
\begin{align*}
\alpha_*(\rho) &= C\operatorname*{ess\,sup}_{|x| \ge \rho/2} |V(x) - 1| + C e^{-c\rho},
&
\varepsilon_k &= \sup_{\rho \ge k\log k/(8\pi)} k\alpha_*(\rho), \\
c_a &= \frac{a_0}{16}\|W\|_{L^2(B_1(0))}^2,
&
\eta_k &= c_a(k^3 + 1)^{-\beta}.
\end{align*}

\begin{lemma}\label{lem:fast}
We have $\varepsilon_k \to 0$ as $k = 2^\ell \to \infty$, and there exist $c, \gamma, \rho_0 > 0$ independent of $k$ such that for large $k = 2^\ell$,
\begin{equation}\label{eq:fastup}
\begin{gathered}
\sup_{\mathcal M_k} J(f) \le km + \varepsilon_k, \\
\sup_{\partial\mathcal M_k \setminus \{\rho = T_0\}} J(f) \le km - c,
\qquad
\sup_{\partial\mathcal M_k \cap \{\rho = T_0\}} J(f) \le km + \frac{\eta_k}{2}.
\end{gathered}
\end{equation}
Moreover, if $y \in \mathcal Y_k^{\mathrm{f}}$ and $w \in H$ satisfy $\|w\|_H \le \rho_0$ and $\int Z_{i,j}^Q w \dd x = 0$ for $1 \le i \le k$, $0 \le j \le n$,
\begin{equation}\label{eq:fastlow}
J(U_Q + w) \ge km + \gamma\|w\|_H^2 + \eta_k.
\end{equation}
\end{lemma}

\begin{proof}
Since $\alpha_*(\rho) = O(\rho^{-\beta})$ and $\beta \ge 1$, we have $\varepsilon_k = O(k^{1 - \beta}(\log k)^{-\beta}) = o(1)$ and $k\alpha_*(T_0) = O(k T_0^{-\beta}) = o(\eta_k)$ for large $k$.
Deleting a shortest chord repeatedly, we obtain chords $s_1, \dots, s_{k - 1} \ge D_*$.
By Lemma~\ref{lem:chord} and \eqref{eq:physraw} at $\lambda = 1$, we have
\[
J(f) \le km - \frac{1}{2}\sum_{j = 1}^{k - 1} I_1(s_j) - c\sum_{i = 1}^k b_i^2 + k\alpha_*(\rho).
\]
From this we obtain the first and third bounds in \eqref{eq:fastup}, and the second when $D(P) = D_*$ or $\max_i |b_i| = b_0$.
When $\rho = k\log k/(8\pi)$, each $1 \le j \le k/2$ leaves at least $k/2$ points, so $s_j < 4\pi\rho/k = (\log k)/2$, proving \eqref{eq:fastup} since
\[
\sum_{j = 1}^{k/2} I_1(s_j) \ge c k^{1/2}(\log k)^{-\nu} \to \infty.
\]

For \eqref{eq:fastlow}, put $V_- = \min\{1, V\}$.
Since $D(Q) \ge c k \to \infty$ and $\min_i |Q_i| \ge k^2 \to \infty$, by Lemma~\ref{lem:coercive} with $V_0 = V_-$ and $B \equiv 1$ and by adding the points of $Q$ one by one via Lemma~\ref{lem:mix}, for large $k$ we have
\[
J_{V_-}''(U_Q)[w, w] \ge 4\gamma\|w\|_H^2,
\qquad
F_1(Q) = km + O(k e^{-3ck/4}).
\]
Since $V_- = 1$ for $|x| > r_V$, by Lemma~\ref{lem:compare} for $(V_-, 1)$ at radius $k^2 > 2 r_V$, together with $J_1'(U_Q)[w] = 0$ from \eqref{eq:kkt} and the Taylor expansion in Lemma~\ref{lem:wall}, for small $\rho_0$ we obtain
\[
\begin{gathered}
|J_{V_-}(U_Q) - F_1(Q)| + \|J_{V_-}'(U_Q) - J_1'(U_Q)\|_{H^*} \le C e^{-c k^2}, \\
J_{V_-}(U_Q + w) \ge km + \gamma\|w\|_H^2 - C e^{-c k}.
\end{gathered}
\]
Picking $Q_i$ of least radius, so $k^2 \le |Q_i| \le k^3$, from \eqref{eq:nearpeak} and $\rho_0 \le \|W\|_{L^2(B_1(0))}/4$ we deduce
\[
\begin{gathered}
\|U_Q + w\|_{L^2(B_1(Q_i))} \ge \|W\|_{L^2(B_1(0))}/2, \\
\frac{1}{2}\int (V - V_-)(U_Q + w)^2 \dd x
\ge \frac{a_0}{2(k^3 + 1)^\beta}\int_{B_1(Q_i)} (U_Q + w)^2 \dd x
\ge 2\eta_k.
\end{gathered}
\]
Since $C e^{-c k} < \eta_k$ for large $k$, \eqref{eq:fastlow} follows.
\end{proof}

\begin{proof}[Proof of Theorem~\ref{th:main} for $\beta\ge1$]
Fix $b_0, \rho_0$ small enough for Step~1 of Lemma~\ref{lem:intersect} at $B \equiv 1$, and take $k = 2^\ell$ large enough for Lemma~\ref{lem:fast} with $\varepsilon_k < \min\{\gamma\rho_0^2/2, m/2\}$.
For $h : \mathcal M_k \to H$, consider
\begin{equation}\label{eq:fasttest}
\int Z_{i,j}^Q\bigl(h(x) - U_Q\bigr)\dd z = 0 \qquad \text{for } 1 \le i \le k \text{ and } 0 \le j \le n
\end{equation}
with $\|h(x) - U_Q\|_H < \rho_0$, matching
\[
\dim\Int\mathcal M_k + \dim\mathcal Y_k^{\mathrm{f}}
= \bigl(2(n - 2) + 2k + 1\bigr) + \bigl((k - 2)(n - 2) + k - 1\bigr) = k(n + 1).
\]
At $h = f$, by Step~1 of Lemma~\ref{lem:intersect} we have $P_i = Q_i$ and $b_i = 0$ after relabeling, hence $\xi_i = 1/k$, $\rho = k^3 \in (k\log k/(8\pi), T_0)$, and $D(P) \ge c k > D_*$.
Linearizing $\rho = k^2/\xi_i$, we get $\rho' = -k^4 \xi_i'$ and $\sum_{i = 1}^k \xi_i' = 0$, so $\rho' = \xi_i' = 0$.
By the equatorial assertion of Lemma~\ref{lem:coincidence}, \eqref{eq:fasttest} with $h=f$ has a unique transverse solution in $\Int\mathcal M_k\times\mathcal Y_k^{\mathrm f}$.

Define $\mathcal D_k^{\mathrm{f}}$ analogously to $\mathcal D_k$ using energy-nonincreasing homotopies $h_t : \mathcal M_k \to H$ fixing $f$ on $\partial\mathcal M_k$.
By Lemma~\ref{lem:fast}, every zero along $h_t$ satisfies
\[
\gamma\|h_t(x) - U_Q\|_H^2 + \eta_k \le J(f(x)) - km,
\]
ruling out $x \in \partial\mathcal M_k$ and $\|h_t(x) - U_Q\|_H = \rho_0$.
If $\min_i \xi_i \to 0$ along a sequence of zeros, pick $i$ attaining it.
Then $|Q_i| = k^2/\xi_i \to \infty$ while $\|h_t(x)\|_{L^2(B_1(Q_i))} \ge \|W\|_{L^2(B_1(0))}/2$, contradicting the uniform $L^2$-tightness of the compact set $\{h_t(x) : (t, x) \in [0, 1] \times \mathcal M_k\} \subset H$.
Hence the zero set is compact. Reparametrizing $h_t$ so that $h_t=f$ near $t=0$ and applying Step~3 of Lemma~\ref{lem:intersect}, we obtain a solution of \eqref{eq:fasttest} with $\|h(x)-U_Q\|_H<\rho_0$ for every $h\in\mathcal D_k^{\mathrm f}$.

Let $c_k = \inf_{h \in \mathcal D_k^{\mathrm{f}}} \max_{x \in \mathcal M_k} J(h(x))$.
By Lemma~\ref{lem:fast} and the intersection above, we obtain
\[
\max_{\partial\mathcal M_k} J(f) \le km + \frac{\eta_k}{2} < km + \eta_k \le c_k \le km + \varepsilon_k.
\]
As in Section~\ref{sec:end}, each $c_k$ is a Palais--Smale level of $J$; since
\[
0 < c_k - km \le \varepsilon_k < m/2
\]
with $\varepsilon_k \to 0$, we obtain infinitely many distinct nonzero residues $c_k \bmod m$, completing the proof by Lemma~\ref{lem:ps}.
\end{proof}

\begin{remark*}
For $0 < \beta < 1$, the remainder in \eqref{eq:power} may be replaced by $o(|x|^{-1}\log|x|)$, since we still have $k\tau_r = o(1)$ in Lemma~\ref{lem:compare} for $B = B_*$ and $r \asymp k\log k$.
For $\beta \ge 1$, no asymptotic expansion is needed: it suffices to assume in place of \eqref{eq:power} the two-sided bound $a_0 |x|^{-\beta} \le V(x) - 1 = o(|x|^{-1}\log|x|)$ as $|x| \to \infty$ for some $a_0 > 0$.
Indeed, we still have $\varepsilon_k = o(1)$ and $k\alpha_*(T_0) = o(\eta_k)$ in Lemma~\ref{lem:fast}.
\end{remark*}

\medskip\noindent\textbf{Acknowledgments.}
Generative AI tools were used in the preparation and revision of this manuscript. All proofs have been independently verified by the author, who takes full responsibility for the final manuscript.

\medskip\noindent\textbf{Conflict of interest.}
The author declares no conflict of interest.

\end{document}